\documentclass[10pt,reqno]{amsart}

\usepackage[T1]{fontenc}
\usepackage{amssymb}
\usepackage{mathtools}
\usepackage{enumitem}
\usepackage[hidelinks]{hyperref}

\newcommand{\R}{\mathbb{R}}
\newcommand{\Z}{\mathbb{Z}}
\newcommand{\C}{\mathbb{C}}
\newcommand{\diff}{\mathrm{d}}
\newcommand{\SO}{\mathrm{SO}}
\newcommand{\GL}{\mathrm{GL}}
\newcommand{\id}{\mathrm{id}}
\newcommand{\so}{\mathfrak{so}}
\newcommand{\CS}{\mathrm{CS}}
\newcommand{\LC}{\mathrm{LC}}

\DeclareMathOperator{\Fr}{Fr}
\DeclareMathOperator{\Sym}{Sym}
\DeclareMathOperator{\End}{End}
\DeclareMathOperator{\grad}{grad}
\newcommand{\trace}{\operatorname{Tr}}
\newcommand{\gl}{\mathfrak{gl}}
\newcommand{\triv}{\mathrm{triv}}
\newcommand{\vol}{\mathrm{vol}_g}
\newcommand{\Cod}{\mathrm{Cod}}
\newcommand{\Gau}{\mathrm{Gau}}
\newcommand{\CSfunc}{\CS(M,\cdot,\cdot)}
\newcommand{\CSval}{\CS(M,g,C)}

\theoremstyle{plain}
\newtheorem{thm}{Theorem}[section]
\newtheorem{prop}[thm]{Proposition}
\newtheorem{lem}[thm]{Lemma}
\newtheorem{cor}[thm]{Corollary}
\newtheorem{fact}[thm]{Fact}
\newtheorem*{mainthm}{Main Theorem}
\newtheorem*{maincor}{Corollary}
\theoremstyle{definition}
\newtheorem{dfn}[thm]{Definition}

\theoremstyle{remark}
\newtheorem{rmk}[thm]{Remark}
\setlist[enumerate]{label=\textup{(\arabic*)},leftmargin=2.3em,itemsep=3pt,topsep=4pt}
\numberwithin{equation}{section}
\AtBeginDocument{\allowdisplaybreaks[4]}

\title{Chern--Simons invariants of statistical 3-manifolds}
\author{Taiju Suzuki}
\address{Department of Mathematics, Institute of Science Tokyo, O-okayama, Meguro, Tokyo, 152-8551, Japan}
\email{suzuki.t.6577@m.isct.ac.jp}
\subjclass[2020]{Primary 53B12; Secondary 58J28, 57K31, 53C18.}
\keywords{Chern--Simons invariant, statistical manifold, 3-manifold, conformally-projectively flat}
\date{}

\begin{document}

\begin{abstract}
In this paper, we define an $\R/\Z$-valued Chern--Simons invariant of a closed oriented statistical $3$-manifold from the associated torsion-free connection.
We first show that this invariant is preserved under conformal-projective changes.
Next, viewing this invariant as a functional on the space of all statistical structures on a closed oriented $3$-manifold, we prove that its critical points are precisely the conformally-projectively flat statistical structures.
This extends the characterization of locally conformally flat metrics by Chern and Simons to statistical manifolds.
\end{abstract}

\maketitle

\setcounter{tocdepth}{2}
\tableofcontents

\section{Introduction}
\label{sec:introduction}

For a closed oriented Riemannian $3$-manifold $(M,g)$, let $s$ be a section of the oriented $\SO(3)$-frame bundle of $(M,g)$ and $\omega_\LC$ the Levi-Civita connection.
Chern and Simons \cite{Chern_Simons} defined the invariant (\S\ref{subsec:cs-forms})
\[
 \CS(M,g)\coloneqq-\frac1{16\pi^2}\int_Ms^*\trace\Bigl(\omega_\LC\wedge\diff\omega_\LC+\frac23\omega_\LC\wedge\omega_\LC\wedge\omega_\LC\Bigr)\pmod\Z.
\]
This is independent of the choice of section and is a conformal invariant of $(M,g)$ \cite[Theorem 6.3]{Chern_Simons}.
Moreover, if we view this invariant as a functional on the space of conformal structures on $M$, its critical points coincide with the conformal classes of locally conformally flat metrics \cite[Corollary 6.14]{Chern_Simons}.
The purpose of this paper is to define a Chern--Simons invariant for statistical structures on closed oriented $3$-manifolds and to extend these two properties.

A statistical structure is a pair consisting of a Riemannian metric $g$ and a torsion-free affine connection $\nabla$ such that $C\coloneqq\nabla g$ is a totally symmetric cubic form, and a manifold equipped with a statistical structure is called a statistical manifold \cite{Lauritzen_stat_manifolds}.
A statistical structure carries the dual connection $\nabla^*$ of $\nabla$ with respect to $g$ \cite[\S3.1]{Amari_Nagaoka}.
When both $\nabla$ and $\nabla^*$ are flat, the structure is called dually flat.
Statistical structures are in one-to-one correspondence with pairs $(g,C)$ consisting of a metric and a totally symmetric cubic form (Remark~\ref{rmk:g-C}), and we also call such a pair a statistical structure.
A typical example is the statistical structure on a family of probability distributions given by the Fisher metric and the associated cubic form \cite[(2.6), (2.28)]{Amari_Nagaoka}.

For a statistical structure $(g,C)$ on a closed oriented $3$-manifold $M$, let $\omega_+$ be the connection form determined by $\nabla$ on the oriented $\GL^+(3,\R)$-frame bundle $\Fr^+(M)$ of $M$.
For a section $s$ of $\Fr^+(M)$, we define the Chern--Simons invariant of the statistical structure (Definition~\ref{dfn:statistical-cs}) by
\[
 \CSval\coloneqq-\frac1{16\pi^2}\int_Ms^*\trace\Bigl(\omega_+\wedge\diff\omega_++\frac23\omega_+\wedge\omega_+\wedge\omega_+\Bigr)\pmod\Z.
\]
This is independent of the choice of section (Lemma~\ref{lem:integrality}) and is invariant under conformal-projective changes of statistical structures (Proposition~\ref{prop:cp-invariance}).
A conformal-projective change \cite[Definition 2.3]{Matsuzoe_realization} transforms the metric conformally and modifies the connection by composing a projective change with its dual (Definition~\ref{dfn:cp}).
In particular, a conformal change of a metric can be regarded as a conformal-projective change of a statistical structure with $C=0$ \cite[\S1]{Kurose_cp}.
A statistical structure is said to be conformally-projectively flat if each point has a neighborhood on which it can be transformed into a dually flat statistical structure by a conformal-projective change (Definition~\ref{dfn:cp-flat}).
Although this condition is local, we follow the literature on statistical manifolds and omit the word ``locally''.

We regard the Chern--Simons invariant of a statistical structure as a functional $\CSfunc\colon(g,C)\mapsto\CSval$ on the space of all statistical structures on $M$.
Our Main Theorem characterizes its critical points as follows.

\begin{mainthm}[Theorem~\ref{thm:critical}]
Let $(g,C)$ be a statistical structure on a closed oriented $3$-manifold $M$. Then $(g,C)$ is a critical point of $\CSfunc$ if and only if $(g,C)$ is conformally-projectively flat.
\end{mainthm}

Several corollaries follow from the Main Theorem and its proof (\S\ref{sec:critical}).
At a critical point $(g,C)$, the critical value equals the Chern--Simons invariant $\CS(M,g)$ of the Levi-Civita connection (Corollary~\ref{cor:delta-zero}~(1)).
When $C=0$, the Main Theorem reduces to the result of Chern and Simons \cite[Corollary 6.14]{Chern_Simons} (Corollary~\ref{cor:c-zero}).
Combining the Main Theorem with Corollary~\ref{cor:delta-zero}~(1) yields the following result for families of conformally-projectively flat statistical structures.

\begin{maincor}[Corollary~\ref{cor:delta-zero}~(2)]
If a smooth family $(g_t,C_t)$ of statistical structures on a closed oriented $3$-manifold $M$ is conformally-projectively flat for each $t$, then the Chern--Simons invariant $\CS(M,g_t)$ of the Levi-Civita connection is constant in $t$.
\end{maincor}

Next, for a fixed metric, we consider the family $(g,\alpha C)$ for a statistical structure $(g,C)$ and $\alpha\in\R$.
Its connection $(1-\alpha)\,\omega_\LC+\alpha\,\omega_+$ corresponds to Amari's $\alpha$-connection \cite[\S2.3]{Amari_Nagaoka}, and we obtain the following result.

\begin{maincor}[Corollary~\ref{cor:alpha}]
Let $(g,C)$ be a conformally-projectively flat statistical structure on a closed oriented $3$-manifold $M$.
\begin{enumerate}
 \item If $g$ is locally conformally flat, then $(g,\alpha C)$ is conformally-projectively flat for all $\alpha\in\R$.
 \item If $g$ is not locally conformally flat, then $(g,\alpha C)$ is conformally-projectively flat if and only if $\alpha=\pm1$.
\end{enumerate}
\end{maincor}

As a computational example, let $(g,C)$ be the statistical structure on the lens space $L(p,1)$ induced by the Sasakian statistical structure with the standard metric on the unit sphere $S^3$ \cite[Examples 2.14, 2.15]{Furuhata_Sasakian_stat}, and consider the family $(g,kC)$ for $k\in\R$.
With the orientation chosen before Proposition~\ref{prop:lens}, we have $\CS(L(p,1),g,kC)\equiv\frac1p\bigl(-1+\frac{k^2}4\bigr)\pmod\Z$, and $(g,kC)$ is a critical point of $\CS(L(p,1),\cdot,\cdot)$ if and only if $k=0$.

This paper is organized as follows: after reviewing the preliminaries in \S\ref{sec:preliminaries}, we define $\CSval$ in \S\ref{sec:cs-invariant}, characterize conformal-projective flatness in \S\ref{sec:local} using the criterion of Matsuzoe \cite[Main theorem]{Matsuzoe_realization} and Kurose \cite[Fact 2.8]{Kurose_cp}, and prove the Main Theorem in \S\ref{sec:critical}.

Throughout this paper, all manifolds and maps between them are assumed to be smooth, and unless otherwise stated, all manifolds are oriented and all sections are global. A closed manifold means a compact manifold without boundary.
A smooth family $X_t$ is a family parameterized by $t$ ranging over an open interval containing $0$; we denote its derivative with respect to $t$ by $\dot X_t$, and the value of this derivative at $t=0$ by $\dot X$.

\section{Preliminaries}
\label{sec:preliminaries}

In this section, we review Chern--Simons forms and Chern--Simons invariants (\S\ref{subsec:cs-forms}), as well as statistical structures and conformal-projective changes (\S\ref{subsec:statistical}).
Since an oriented $3$-manifold $M$ is parallelizable, its oriented $\GL^+(3,\R)$-frame bundle $\Fr^+(M)$ is trivial, and all connections used below to construct Chern--Simons forms are connections on this bundle.
We write $\mathcal A^k(X;V)$ for the space of $k$-forms on a manifold $X$ with values in a vector bundle $V$.
The product of matrix-valued forms is defined by combining the wedge product of entries with matrix multiplication, and is denoted by $\wedge$.

\subsection{Chern--Simons forms and Chern--Simons invariants}
\label{subsec:cs-forms}

The adjoint bundle of $\Fr^+(M)$ is $\End(TM)$, and elements of $\mathcal A^p(M;\End(TM))$ and $\mathcal A^p(M;TM)$ are identified with tensorial $\gl(3,\R)$-valued and $\R^3$-valued $p$-forms on $\Fr^+(M)$, respectively.
For a connection $\omega\in\mathcal A^1(\Fr^+(M);\gl(3,\R))$ on $\Fr^+(M)$, we write $\Omega\coloneqq\diff\omega+\omega\wedge\omega$ for its curvature, and we define the exterior covariant derivatives of $X\in\mathcal A^p(M;\End(TM))$ and $H\in\mathcal A^p(M;TM)$ on $\Fr^+(M)$ by
\[
 \diff_\omega X\coloneqq\diff X+\omega\wedge X-(-1)^pX\wedge\omega,\quad
 \diff_\omega H\coloneqq\diff H+\omega\wedge H.
\]
The right-hand sides are again tensorial, and we have $\diff_\omega\diff_\omega H=\Omega\wedge H$.

For a connection $\omega$ on $\Fr^+(M)$, we define the Chern--Simons form by
\[
 \CS(\omega)\coloneqq-\frac1{16\pi^2}\trace\Bigl(\omega\wedge\diff\omega+\frac23\omega\wedge\omega\wedge\omega\Bigr)\in\mathcal A^3(\Fr^+(M);\R).
\]
This is $\frac12$ times the transgression form defined by Chern and Simons \cite[(3.1), (3.5)]{Chern_Simons} for the invariant polynomial $-\frac1{8\pi^2}\trace(AB)$ on $\gl(3,\R)$.
On $\so(3)$, this polynomial coincides with the first Pontryagin polynomial of Chern and Simons \cite[\S6, p.~64]{Chern_Simons}.

For two connections $\omega_0,\omega_1$ on $\Fr^+(M)$, we set $\sigma\coloneqq\omega_1-\omega_0\in\mathcal A^1(M;\End(TM))$ and $\omega_t\coloneqq\omega_0+t\sigma$ for $t\in[0,1]$.
Following \cite[Definition 1.6]{Dupont_Johansen}, we define the relative Chern--Simons form by
\[
 \CS(\omega_1,\omega_0)\coloneqq-\frac1{8\pi^2}\int_0^1\trace(\sigma\wedge\Omega_t)\,\diff t\in\mathcal A^3(M;\R).
\]
Here $\Omega_t$ is the curvature of $\omega_t$.
Since the integrand is a basic form on $\Fr^+(M)$, the right-hand side is a 3-form on $M$.
Substituting $\Omega_t=\Omega_0+t\,\diff_{\omega_0}\sigma+t^2\sigma\wedge\sigma$ and integrating with respect to $t$, we obtain
\begin{equation}
 \CS(\omega_1,\omega_0)=-\frac1{16\pi^2}\trace\Bigl(\sigma\wedge\diff_{\omega_0}\sigma+\frac23\sigma\wedge\sigma\wedge\sigma+2\sigma\wedge\Omega_0\Bigr).
 \label{eq:relative-cs}
\end{equation}
For connections $\omega_0,\omega_1,\omega_2$, the relative Chern--Simons form satisfies the following antisymmetry and cocycle condition \cite[(1.7), (1.14)]{Dupont_Johansen}:
\begin{align}
 \CS(\omega_1,\omega_0)&=-\CS(\omega_0,\omega_1), \label{eq:antisymmetry}\\
 \CS(\omega_1,\omega_0)+\CS(\omega_2,\omega_1)-\CS(\omega_2,\omega_0)&=-\frac1{16\pi^2}\diff\trace\bigl((\omega_1-\omega_0)\wedge(\omega_2-\omega_1)\bigr).
 \label{eq:cocycle}
\end{align}
When we integrate the cocycle condition over a closed manifold $M$, the right-hand side vanishes by Stokes' theorem, so that
\begin{equation}
 \int_M\CS(\omega_2,\omega_0)=\int_M\CS(\omega_2,\omega_1)+\int_M\CS(\omega_1,\omega_0).
 \label{eq:cocycle-integral}
\end{equation}

Next, we observe that the pullback of the Chern--Simons form by a section coincides with the relative Chern--Simons form with respect to the trivial connection.
We denote by $\omega_\triv^s$ the trivial connection determined by a section $s$.
For a connection $\omega$, we set $\omega_0=\omega_\triv^s$ in \eqref{eq:relative-cs} and write the right-hand side in matrix form with respect to the frame $s$; since $s^*\omega_\triv^s=0$, this yields $\CS(\omega,\omega_\triv^s)=s^*\CS(\omega)\in\mathcal A^3(M;\R)$.
Applying \eqref{eq:cocycle-integral} to the connections $\omega_\triv^s$, $\omega_0$, and $\omega_1$ on a closed manifold $M$, we obtain
\begin{equation}
 \int_Ms^*\CS(\omega_1)-\int_Ms^*\CS(\omega_0)=\int_M\CS(\omega_1,\omega_0)\in\R.
 \label{eq:difference-integral}
\end{equation}

\begin{lem}
\label{lem:integrality}
Let $M$ be a closed $3$-manifold. For a connection $\omega$ on $\Fr^+(M)$ and a section $s$, $\int_Ms^*\CS(\omega)\bmod\Z$ is independent of the choice of $s$.
\end{lem}

\begin{proof}
Any other section can be written as $sk$ for a map $k\colon M\to\GL^+(3,\R)$.
Let $\omega_{\mathrm{MC}}$ be the Maurer--Cartan form on $\GL^+(3,\R)$, and let $\CS(\omega_{\mathrm{MC}})\in\mathcal A^3(\GL^+(3,\R);\R)$ be the form obtained by replacing $\omega$ with $\omega_{\mathrm{MC}}$ in the expression for $\CS(\omega)$.
A direct computation shows that $\CS(\omega_{\mathrm{MC}})$ is closed, because $\omega_{\mathrm{MC}}$ satisfies the Maurer--Cartan equation $\diff\omega_{\mathrm{MC}}+\omega_{\mathrm{MC}}\wedge\omega_{\mathrm{MC}}=0$.
Since $(sk)^*\omega_\triv^s=k^*\omega_{\mathrm{MC}}$, applying $\CS(\omega,\omega_\triv^s)=s^*\CS(\omega)$ to the connection $\omega_\triv^s$ and the section $sk$ yields $\CS(\omega_\triv^s,\omega_\triv^{sk})=k^*\CS(\omega_{\mathrm{MC}})$.
Hence, applying \eqref{eq:cocycle-integral} to $\omega_\triv^{sk}$, $\omega_\triv^s$, and $\omega$, we obtain
\[
 \int_M(sk)^*\CS(\omega)-\int_Ms^*\CS(\omega)=\int_M\CS(\omega_\triv^s,\omega_\triv^{sk})=\int_Mk^*\CS(\omega_{\mathrm{MC}}).
\]
Since the inclusion $\SO(3)\subset\GL^+(3,\R)$ is a homotopy equivalence and the restriction of $\CS(\omega_{\mathrm{MC}})$ to $\SO(3)$ represents an integral cohomology class \cite[(5.13)]{Chern_Simons}, the right-hand side is an integer.
\end{proof}

Now let $\omega_t$ be any smooth family of connections, with curvature $\Omega_t$; then $\dot\omega_t\in\mathcal A^1(M;\End(TM))$.
On a closed $3$-manifold $M$, we pull back the variation formula for the Chern--Simons form \cite[Proposition 3.8]{Chern_Simons} by a section and apply \eqref{eq:difference-integral} to obtain
\begin{equation}
 \frac{\diff}{\diff t}\int_M\CS(\omega_t,\omega_0)=-\frac1{8\pi^2}\int_M\trace(\dot\omega_t\wedge\Omega_t).
 \label{eq:first-variation-cs}
\end{equation}

For a Riemannian metric $g$ on a closed $3$-manifold $M$, we write $\omega_\LC$ for its Levi-Civita connection, and for a section $s$ of $\Fr^+(M)$ we define the Chern--Simons invariant of the Levi-Civita connection by
\[
 \CS(M,g)\coloneqq\int_Ms^*\CS(\omega_\LC)\pmod\Z.
\]
By Lemma~\ref{lem:integrality}, this is independent of the choice of section. It coincides with the invariant $\Phi(M)$ of \cite[\S6]{Chern_Simons} and depends only on the conformal class of $g$ \cite[Theorem 6.3]{Chern_Simons}.

\subsection{Statistical structures and conformal-projective changes}
\label{subsec:statistical}
\label{subsec:cp}

\begin{dfn}[{\cite{Lauritzen_stat_manifolds}; for dual connections, \cite[\S3.1, (3.1)]{Amari_Nagaoka}; for dual flatness, \cite[\S3.3, p.~58]{Amari_Nagaoka}}]
\label{dfn:statistical}
For a Riemannian metric $g$ and an affine connection $\nabla$ on a manifold $M$, we define the cubic form $C$ and the dual connection $\nabla^*$ of $\nabla$ with respect to $g$ by
\[
 C(X,Y,Z)\coloneqq(\nabla_Xg)(Y,Z),\quad Xg(Y,Z)=g(\nabla_XY,Z)+g(Y,\nabla^*_XZ).
\]
A statistical structure on $M$ is a pair consisting of a Riemannian metric $g$ and a torsion-free affine connection $\nabla$ such that $C$ is totally symmetric.
A manifold equipped with a statistical structure is called a statistical manifold.
When both $\nabla$ and $\nabla^*$ are flat, the statistical structure $(g,\nabla)$ is called dually flat.
Through the one-to-one correspondence in Remark~\ref{rmk:g-C}, we also call the pair $(g,C)$ a statistical structure in this paper.
\end{dfn}

From the definitions of $C$ and the dual connection, we have
\begin{equation}
 C(X,Y,Z)=Xg(Y,Z)-g(\nabla_XY,Z)-g(Y,\nabla_XZ)=g(\nabla^*_XZ-\nabla_XZ,Y).
 \label{eq:nabla-g}
\end{equation}

\begin{fact}[{\cite[Proposition 3.8]{Lauritzen_stat_manifolds}}]
\label{fact:statistical}
Let $g$ be a Riemannian metric and $\nabla$ a torsion-free affine connection. The following are equivalent.
\begin{enumerate}
 \item $C$ is totally symmetric; that is, $(g,\nabla)$ is a statistical structure.
 \item $\nabla^*$ is torsion-free.
 \item The Levi-Civita connection $\nabla^{\LC}$ of $g$ is $\frac12(\nabla+\nabla^*)$.
\end{enumerate}
\end{fact}

Throughout this paper, for a statistical structure $(g,\nabla)$, we write $\omega_+$, $\omega_-$, and $\omega_\LC$ for the connections on $\Fr^+(M)$ determined by $\nabla$, $\nabla^*$, and $\nabla^{\LC}$, respectively, and we say that $\omega_+$ and $\omega_-$ are dual to each other.

For the computations that follow, we summarize our notation in an orthonormal frame.
We take a positively oriented orthonormal frame $(e_i)$ for $g$ and its dual coframe $(e^i)$, and define the volume form by $\vol\coloneqq e^1\wedge e^2\wedge e^3$.
Let $\nabla$ be the covariant derivative determined by a connection $\omega$; we denote the matrix of $\omega$ in this frame by the same symbol $\omega$, defined by
\[
 (\nabla e_1,\nabla e_2,\nabla e_3)=(e_1,e_2,e_3)\,\omega.
\]
We identify $\End(TM)$-valued forms with matrix-valued forms, and a $TM$-valued form $(e_1,e_2,e_3)H$ with the column vector $H$ of forms.
The curvature and exterior covariant derivative in \S\ref{subsec:cs-forms} are given by the same formulas in this frame.
In particular, the identity map $TM\to TM$ corresponds to the column vector of 1-forms $e\coloneqq(e^1,e^2,e^3)^{\mathsf T}\in\mathcal A^1(M;TM)$, and $\diff_\omega e$ represents the torsion of $\nabla$.
We write $(\cdot)^{\so}$, $(\cdot)^{\Sym}$, and $(\cdot)^{\mathsf T}$ for the skew-symmetric part, symmetric part, and adjoint with respect to $g$ of an $\End(TM)$-valued form.
In an orthonormal frame, these are the same operations on matrices, with the adjoint given by the transpose; for a matrix-valued $p$-form $\alpha$ and a matrix-valued $q$-form $\beta$, we have
\[
 (\alpha\wedge\beta)^{\mathsf T}=(-1)^{pq}\beta^{\mathsf T}\wedge\alpha^{\mathsf T}.
\]
For a 1-form $u$, let $u^\sharp$ be the vector field satisfying $g(X,u^\sharp)=u(X)$ for all vector fields $X$, and define the gradient of a function $f$ with respect to $g$ by $\grad_gf\coloneqq(\diff f)^\sharp$.
In an orthonormal frame, regarding $u^\sharp$ and $\grad_gf$ as column vectors of functions, we have
\[
 u=e^{\mathsf T}u^\sharp,\quad \grad_gf=(e_1f,e_2f,e_3f)^{\mathsf T}.
\]
Since the trace of the product of a symmetric matrix and a skew-symmetric matrix is zero, for a symmetric matrix-valued form $\alpha$ and a skew-symmetric matrix-valued form $\beta$ we have
\begin{equation}
 \trace(\alpha\wedge\beta)=0.
 \label{eq:trace-sym-skew}
\end{equation}

In an orthonormal frame, the definition of the dual connection gives $\omega_-=-\omega_+^{\mathsf T}$, so Fact~\ref{fact:statistical}~(3) can be restated as $\omega_\LC=\omega_+^{\so}$.
Setting $a\coloneqq\omega_+-\omega_\LC\in\mathcal A^1(M;\End(TM))$, we have $a=\omega_+^{\Sym}$ in an orthonormal frame, and for a statistical structure we obtain
\begin{equation}
 \omega_\pm=\omega_\LC\pm a,\quad C(X,Y,Z)=-2g(a(X)Y,Z).
 \label{eq:omega-pm}
\end{equation}
The formula for $C$ follows by substituting $\nabla^*-\nabla=-2a$ into \eqref{eq:nabla-g} and using the symmetry of $a$.
Since $\omega_\pm$ do not in general preserve the metric, we treat them as connections on $\Fr^+(M)$ rather than on the orthonormal frame bundle.
This allows us to compare statistical structures with different metrics on the same bundle.
Because $\omega_\LC$ is torsion-free, $\omega_\pm$ are torsion-free if and only if
\begin{equation}
 a\wedge e=0.
 \label{eq:torsion}
\end{equation}
By the symmetry of $a$, taking the transpose also gives $e^{\mathsf T}\wedge a=0$.

\begin{rmk}[{\cite[Proposition 3.1]{Lauritzen_stat_manifolds}}]
\label{rmk:g-C}
For an $\End(TM)$-valued 1-form $a$, we have $(a\wedge e)(X,Y)=a(X)Y-a(Y)X$, so $C(X,Y,Z)=-2g(a(X)Y,Z)$ is totally symmetric if and only if $a$ is symmetric with respect to $g$ and satisfies \eqref{eq:torsion}.
Hence, by Fact~\ref{fact:statistical}, statistical structures on $M$ are in one-to-one correspondence with pairs consisting of a Riemannian metric $g$ and a totally symmetric cubic form $C$.
\end{rmk}

Let $\Omega_\pm$ and $\Omega_\LC$ be the curvatures of $\omega_\pm$ and $\omega_\LC$, respectively; then $\Omega_\pm=\Omega_\LC\pm\diff_{\omega_\LC}a+a\wedge a$.
Since $\Omega_\LC$ and $a\wedge a$ are skew-symmetric and $\diff_{\omega_\LC}a$ is symmetric, we have
\begin{equation}
 \Omega_\pm^{\so}=\Omega_\LC+a\wedge a,\quad \Omega_\pm^{\Sym}=\pm\diff_{\omega_\LC}a.
 \label{eq:curvature}
\end{equation}
We write $\Omega^{\so}\coloneqq\Omega_+^{\so}=\Omega_-^{\so}$.
By \eqref{eq:curvature}, a statistical structure is dually flat if and only if $\Omega_+=0$, or equivalently, $\Omega_-=0$.

\begin{dfn}[{\cite[Definition 2.3]{Matsuzoe_realization}, \cite[(1.1), (1.2)]{Kurose_cp}}]
\label{dfn:cp}
Let $(g,\nabla)$ be a statistical structure on a manifold $M$, and let $f,h\in C^\infty(M)$.
We define the conformal-projective change of $(g,\nabla)$ by $(f,h)$ to be the pair $(\widehat g,\widehat\nabla)$ given by
\begin{equation}
 \begin{aligned}
 \widehat g&\coloneqq\exp(2f)g,\\
 \widehat\nabla_XY&\coloneqq\nabla_XY+\diff(f-h)(X)Y+\diff(f-h)(Y)X-g(X,Y)\grad_g(f+h).
 \end{aligned}
 \label{eq:cp}
\end{equation}
When a statistical structure is written as $(g,C)$, we call $(\widehat g,\widehat C)$ the conformal-projective change of $(g,C)$, where $\widehat C$ is the cubic form corresponding to $(\widehat g,\widehat\nabla)$.
For functions $f,h$ on an open subset $U\subset M$, the same formulas define the conformal-projective change of the restriction of $(g,\nabla)$ to $U$.
\end{dfn}

To examine the behavior of the invariant in \S\ref{subsec:trace-split}, we record how $\omega_\LC$ and $a$ transform under a conformal-projective change.
We write $\widehat\omega_\LC$ for the connection on $\Fr^+(M)$ determined by the Levi-Civita connection $\widehat\nabla^{\LC}$ of $\widehat g$.
By a direct computation from the Koszul formula, we have $\widehat\nabla^{\LC}_XY=\nabla^{\LC}_XY+\diff f(X)Y+\diff f(Y)X-g(X,Y)\grad_gf$.
Writing this in matrix form with respect to an orthonormal frame $(e_i)$ for $g$, we obtain
\begin{equation}
 \widehat\omega_\LC=\omega_\LC+\diff f\,\id+K,\quad K\coloneqq e\,(\grad_gf)^{\mathsf T}-(\grad_gf)\,e^{\mathsf T}.
 \label{eq:cp-LC}
\end{equation}
For $\widehat a\coloneqq\widehat\nabla-\widehat\nabla^{\LC}$, subtracting $\widehat\nabla^{\LC}$ from \eqref{eq:cp} yields
\begin{equation}
 \widehat a(X)Y=a(X)Y-\diff h(X)Y-\diff h(Y)X-g(X,Y)\grad_gh.
 \label{eq:cp-a}
\end{equation}
Since $\widehat a$ satisfies $\widehat a\wedge e=0$ and is symmetric with respect to $g$, hence also with respect to $\widehat g$, the pair $(\widehat g,\widehat\nabla)$ is again a statistical structure.
Moreover, composing the conformal-projective changes by $(f_1,h_1)$ and $(f_2,h_2)$ yields the conformal-projective change by $(f_1+f_2,h_1+h_2)$.

\begin{dfn}[{\cite[Definition 2.5]{Matsuzoe_realization}, \cite[\S1]{Kurose_cp}}]
\label{dfn:cp-flat}
A statistical structure $(g,C)$ is called conformally-projectively flat if, for each point, there exist an open neighborhood $U$ and $f,h\in C^\infty(U)$ such that the conformal-projective change by $(f,h)$ transforms it into a dually flat statistical structure on $U$.
\end{dfn}

Although the condition is local, we follow the references above and omit the word ``locally''.

\section{Chern--Simons invariants of statistical structures}
\label{sec:cs-invariant}

In this section, we define the Chern--Simons invariant of a statistical structure and prove its invariance under conformal-projective changes using a decomposition with respect to the trace of the cubic form.

Throughout this section, let $(g,C)$ be a statistical structure on a closed $3$-manifold $M$.

\subsection{Definition of the invariant}
\label{subsec:definition}
\label{subsec:cp-invariance}

\begin{lem}
\label{lem:relative-forms}
\begin{enumerate}
 \item $\CS(\omega_+,\omega_\LC)=\CS(\omega_-,\omega_\LC)=-\frac1{16\pi^2}\trace(a\wedge\diff_{\omega_\LC}a)\in\mathcal A^3(M;\R)$.
 \item $\CS(\omega_+,\omega_-)=0\in\mathcal A^3(M;\R)$.
\end{enumerate}
\end{lem}

\begin{proof}
(1) When we substitute $\omega_1=\omega_\pm$ and $\omega_0=\omega_\LC$ into \eqref{eq:relative-cs}, the difference is $\pm a$.
Since $\Omega_\LC$ and $a\wedge a$ are skew-symmetric matrix-valued forms and $a$ is a symmetric matrix-valued form, \eqref{eq:trace-sym-skew} implies that $\trace(a\wedge\Omega_\LC)$ and $\trace(a\wedge a\wedge a)$ vanish.
The remaining term $-\frac1{16\pi^2}\trace\bigl((\pm a)\wedge\diff_{\omega_\LC}(\pm a)\bigr)$ is independent of the sign $\pm$.

(2) When we apply the cocycle condition \eqref{eq:cocycle} to $\omega_-$, $\omega_\LC$, and $\omega_+$, both differences are equal to $a$, and since $a\wedge a$ is skew-symmetric we have $\trace(a\wedge a)=0$.
Hence \eqref{eq:antisymmetry} and (1) yield $\CS(\omega_+,\omega_-)=\CS(\omega_+,\omega_\LC)-\CS(\omega_-,\omega_\LC)=0$.
\end{proof}

\begin{dfn}[{a version for statistical structures of \cite[(6.2)]{Chern_Simons}, \cite[Definition 3]{Moroianu_Cotton}}]
\label{dfn:statistical-cs}
For a section $s$ of $\Fr^+(M)$, we define the Chern--Simons invariant of the statistical structure $(g,C)$ by
\[
 \CSval\coloneqq\int_Ms^*\CS(\omega_+)\pmod\Z.
\]
By Lemma~\ref{lem:integrality}, this is independent of the choice of section.
\end{dfn}

To express the difference from the Chern--Simons invariant of the Levi-Civita connection, we define $\Delta(g,C)$ as follows; by Lemma~\ref{lem:relative-forms}~(1),
\[
 \Delta(g,C)\coloneqq\int_M\CS(\omega_+,\omega_\LC)=-\frac1{16\pi^2}\int_M\trace(a\wedge\diff_{\omega_\LC}a)\in\R.
\]
By \eqref{eq:difference-integral},
\begin{equation}
 \CSval\equiv\CS(M,g)+\Delta(g,C)\pmod\Z.
 \label{eq:fundamental-formula}
\end{equation}
When the metric $g$ is fixed, $a$ is linear in $C$ by \eqref{eq:omega-pm}, so $\Delta(g,\cdot)$ is a quadratic form on cubic forms; in particular, for any $\alpha\in\R$,
\begin{equation}
 \Delta(g,\alpha C)=\alpha^2\Delta(g,C).
 \label{eq:delta-homogeneous}
\end{equation}
Taking $\alpha=0$ and $\alpha=-1$ in \eqref{eq:delta-homogeneous} and \eqref{eq:fundamental-formula} gives $\CS(M,g,0)=\CS(M,g)$ and $\CS(M,g,-C)=\CSval$.

\begin{rmk}
\label{rmk:bbg}
Bla\v{z}i\'c, Bokan, and Gilkey \cite[\S6]{Blazic_Bokan_Gilkey} define an $\R/\Z$-valued invariant of connections on the tangent bundle of an orientable compact $3$-manifold, given by the first Pontryagin form.
Under their normalization \cite[Definition 2.1]{Blazic_Bokan_Gilkey}, and after transposing the connection matrices, $\CSval$ coincides with the invariant of $\omega_+$ given by $\frac14\mathrm{Ch}_2$.
They also show \cite[Lemma 5.1 (2)]{Blazic_Bokan_Gilkey} that for conjugate triples induced by relative normalizations of affine hypersurfaces \cite[\S3]{Blazic_Bokan_Gilkey}, secondary characteristic classes are invariant under conformal-projective changes \cite[(3.3)]{Blazic_Bokan_Gilkey} with $f=h$ in Definition~\ref{dfn:cp}.
When the metric is positive definite, a conjugate triple is a pair consisting of a statistical structure and its dual connection.
For $\CSval$ in dimension $3$, Proposition~\ref{prop:cp-invariance} extends this invariance to arbitrary statistical structures and conformal-projective changes by two functions.
\end{rmk}

\subsection{Trace decomposition and conformal-projective invariance}
\label{subsec:trace-split}
In this subsection, we prove the invariance of $\CSval$ under conformal-projective changes.
Under a conformal-projective change, the traceless part of $a$ is unchanged \cite[Proposition 4.1]{Matsuzoe_traceless}, while the trace $\trace a$ changes only by an exact form (Proposition~\ref{prop:cp-invariance}~(1)).
Therefore, if we split $a$ into its trace part and its traceless part, the invariant can be expressed as the sum of $\CS(M,g)$ and the terms corresponding to these two parts (Proposition~\ref{prop:trace-split}), and the conformal-projective invariance of each term follows (Proposition~\ref{prop:cp-invariance}~(3)).
This decomposition is also used in \S\ref{sec:local} and \S\ref{sec:critical}.

To split $a$ into its trace part and its traceless part so that each determines a statistical structure, we introduce the linear map $b\colon\mathcal A^1(M;\R)\to\mathcal A^1(M;\End(TM))$ associated with $g$, given for $u\in\mathcal A^1(M;\R)$ by
\begin{equation}
 b(u)(X)Y\coloneqq u(X)Y+u(Y)X+g(X,Y)\,u^\sharp.
 \label{eq:b}
\end{equation}

\begin{lem}
\label{lem:b}
For $u\in\mathcal A^1(M;\R)$, the following hold.
\begin{enumerate}
 \item $b(u)$ is symmetric with respect to $g$ and satisfies $b(u)\wedge e=0$.
 \item $\trace b(u)=5u$.
 \item $b(u)$ depends only on the conformal class of $g$.
 \item In an orthonormal frame for $g$, $b(u)=u\,\id+e\,(u^\sharp)^{\mathsf T}+u^\sharp\,e^{\mathsf T}$.
\end{enumerate}
\end{lem}

\begin{proof}
(1) By \eqref{eq:b}, $g\bigl(b(u)(X)Y,Z\bigr)=u(X)\,g(Y,Z)+u(Y)\,g(Z,X)+u(Z)\,g(X,Y)$, which is totally symmetric in $X,Y,Z$, so the claim follows by applying Remark~\ref{rmk:g-C} to $a=b(u)$.

(2) For a vector $v$ and a 1-form $\theta$, the trace of the linear map $Y\mapsto\theta(Y)v$ is $\theta(v)$.
Hence, for each $X$, the traces of the three terms on the right-hand side of \eqref{eq:b}, viewed as linear maps in $Y$, are $3u(X)$, $u(X)$, and $g(X,u^\sharp)=u(X)$, so $\trace b(u)=5u$.

(3) In \eqref{eq:b}, the only term that depends on $g$ is $g(X,Y)\,u^\sharp$.
Replacing $g$ by $\exp(2f)g$ for a function $f$ replaces $u^\sharp$ by $\exp(-2f)u^\sharp$, so $g(X,Y)\,u^\sharp$ is unchanged.

(4) In an orthonormal frame, the components of $u^\sharp$ are $u(e_i)$, and the matrices of the three terms on the right-hand side of \eqref{eq:b} are $u\,\id$, $e\,(u^\sharp)^{\mathsf T}$, and $u^\sharp\,e^{\mathsf T}$, respectively.
\end{proof}

\begin{dfn}[{\cite[(2)]{Matsuzoe_traceless}}]
\label{dfn:trace-free}
For a statistical structure $(g,C)$, we set
\begin{equation}
 a^{\circ}\coloneqq a-\tfrac15\,b(\trace a).
 \label{eq:a0}
\end{equation}
We call the cubic form $C^{\circ}(X,Y,Z)\coloneqq-2g(a^{\circ}(X)Y,Z)$ corresponding to $a^{\circ}$ the traceless part of $C$.
When $\trace a=0$, $(g,C)$ is said to be traceless.
\end{dfn}

In an orthonormal frame $(e_i)$ for $g$, the 1-form $\trace a\in\mathcal A^1(M;\R)$ satisfies $(\trace a)(X)=-\frac12\sum_{i=1}^3C(X,e_i,e_i)$ by \eqref{eq:omega-pm}, so it is $3$ times the Tchebychev form of Matsuzoe \cite[\S2]{Matsuzoe_traceless}, and \eqref{eq:a0} is the case $n=3$ of \cite[(2)]{Matsuzoe_traceless}.
By Lemma~\ref{lem:b}~(2), we have $\trace b(\trace a)=5\trace a$, and hence $\trace a^{\circ}=0$.
Moreover, symmetry with respect to $g$ and \eqref{eq:torsion} are linear conditions in $a$; they hold for $a$ and, by Lemma~\ref{lem:b}~(1), for $b(\trace a)$, and hence also for $a^{\circ}$.
Therefore, by Remark~\ref{rmk:g-C}, $(g,C^{\circ})$ is a statistical structure, and $a=a^{\circ}+\frac15b(\trace a)$ decomposes $a$ into its traceless part $a^{\circ}$ and its trace part $\frac15b(\trace a)$.

\begin{prop}
\label{prop:trace-split}
For the connection $\omega_\LC+a^{\circ}$ of $(g,C^{\circ})$, the following identities hold in $\mathcal A^3(M;\R)$:
\begin{equation}
 \begin{aligned}
 \CS(\omega_+,\omega_\LC)&=\CS(\omega_\LC+a^{\circ},\omega_\LC)+\CS(\omega_+,\omega_\LC+a^{\circ}),\\
 \CS(\omega_+,\omega_\LC+a^{\circ})&=-\frac1{80\pi^2}(\trace a)\wedge\diff(\trace a).
 \end{aligned}
 \label{eq:trace-split}
\end{equation}
In particular,
\begin{align}
 \Delta(g,C)&=\Delta(g,C^{\circ})-\frac1{80\pi^2}\int_M(\trace a)\wedge\diff(\trace a), \notag\\
 \CSval&\equiv\CS(M,g)+\Delta(g,C^{\circ})-\frac1{80\pi^2}\int_M(\trace a)\wedge\diff(\trace a)\pmod\Z.\label{eq:cs-split}
\end{align}
\end{prop}

\begin{proof}
We compute in an orthonormal frame for $g$, and set $u\coloneqq\trace a$ and $\sigma\coloneqq\omega_+-(\omega_\LC+a^{\circ})=\frac15b(u)$ by \eqref{eq:a0}.
We use two facts.
First, $\Omega_\LC$ is skew-symmetric, and so is $\alpha\wedge\alpha$ for a symmetric matrix-valued 1-form $\alpha$; hence \eqref{eq:trace-sym-skew} applies to these forms.
Second, if a symmetric matrix-valued $p$-form $Z$ satisfies $Z\wedge e=0$, then taking the transpose gives $e^{\mathsf T}\wedge Z=0$, and Lemma~\ref{lem:b}~(4) and the cyclicity of the trace yield
\[
 \trace\bigl(b(u)\wedge Z\bigr)=u\wedge\trace Z+(-1)^p(u^\sharp)^{\mathsf T}(Z\wedge e)+(e^{\mathsf T}\wedge Z)\,u^\sharp=u\wedge\trace Z.
\]
Since $\omega_\LC$ is skew-symmetric and $\diff_{\omega_\LC}e=0$, this applies to $Z=c$ and $Z=\diff_{\omega_\LC}c$ for $c=a^{\circ}$ and, by Lemma~\ref{lem:b}~(1), for $c=b(u)$; moreover, $\trace\diff_{\omega_\LC}c=\diff\trace c$.

The curvature of $\omega_\LC+a^{\circ}$ and the exterior covariant derivative of $\sigma$ with respect to $\omega_\LC+a^{\circ}$ are given by
\begin{align*}
 \diff(\omega_\LC+a^{\circ})+(\omega_\LC+a^{\circ})\wedge(\omega_\LC+a^{\circ})&=\Omega_\LC+\diff_{\omega_\LC}a^{\circ}+a^{\circ}\wedge a^{\circ},\\
 \diff_{\omega_\LC+a^{\circ}}\sigma&=\diff_{\omega_\LC}\sigma+a^{\circ}\wedge\sigma+\sigma\wedge a^{\circ}.
\end{align*}
Substituting these into \eqref{eq:relative-cs}, we obtain
\begin{align*}
 \CS(\omega_+,\omega_\LC+a^{\circ})
 &=-\frac1{16\pi^2}\trace\Bigl(\sigma\wedge\diff_{\omega_\LC}\sigma+2\sigma\wedge\sigma\wedge a^{\circ}+\frac23\sigma\wedge\sigma\wedge\sigma\\
 &\qquad+2\sigma\wedge(\Omega_\LC+\diff_{\omega_\LC}a^{\circ}+a^{\circ}\wedge a^{\circ})\Bigr)\\
 &=-\frac1{16\pi^2}\trace\bigl(\sigma\wedge\diff_{\omega_\LC}\sigma+2\sigma\wedge\diff_{\omega_\LC}a^{\circ}\bigr)\\
 &=-\frac1{16\pi^2}\Bigl(\frac1{25}u\wedge\diff\trace b(u)+\frac25u\wedge\diff\trace a^{\circ}\Bigr)
  =-\frac1{80\pi^2}u\wedge\diff u.
\end{align*}
Here the second equality follows from the first fact, and the remaining ones from the second fact, Lemma~\ref{lem:b}~(2), and $\trace a^{\circ}=0$.
This is the second identity in \eqref{eq:trace-split}.
By the second fact, $\trace(a^{\circ}\wedge\sigma)=-\frac15u\wedge\trace a^{\circ}=0$, so the right-hand side of the cocycle condition \eqref{eq:cocycle} for $\omega_\LC$, $\omega_\LC+a^{\circ}$, and $\omega_+$ vanishes, which gives the first identity.
Integrating \eqref{eq:trace-split} and using the definition of $\Delta$ together with \eqref{eq:fundamental-formula} yields \eqref{eq:cs-split}.
\end{proof}

By \eqref{eq:b}, the transformation \eqref{eq:cp-a} of $a$ under a conformal-projective change can be written as $\widehat a=a-b(\diff h)$.

\begin{prop}
\label{prop:cp-invariance}
Let $(\widehat g,\widehat C)$ be the conformal-projective change of $(g,C)$ by functions $(f,h)$ on $M$ (Definition~\ref{dfn:cp}), and let $\widehat a^{\circ}$ and $\widehat C^{\circ}$ be the traceless parts of $(\widehat g,\widehat C)$.
\begin{enumerate}
 \item $\trace\widehat a=\trace a-5\,\diff h$ and $\widehat a^{\circ}=a^{\circ}$.
 That is, $(\widehat g,\widehat C^{\circ})$ is the conformal-projective change of $(g,C^{\circ})$ by the functions $(f,0)$.
 \item $\trace(\widehat a^{\circ}\wedge\diff_{\widehat\omega_\LC}\widehat a^{\circ})=\trace(a^{\circ}\wedge\diff_{\omega_\LC}a^{\circ})\in\mathcal A^3(M;\R)$.
 \item Each of the three terms $\CS(M,g)$, $\Delta(g,C^{\circ})$, and $\int_M(\trace a)\wedge\diff(\trace a)$ in \eqref{eq:cs-split} is invariant under conformal-projective changes.
 In particular, $\Delta(\widehat g,\widehat C)=\Delta(g,C)$ and $\CS(M,\widehat g,\widehat C)=\CSval$.
\end{enumerate}
\end{prop}

\begin{proof}
(1) Since $b$ depends only on the conformal class of $g$ by Lemma~\ref{lem:b}~(3), $\widehat a=a-b(\diff h)$ and Lemma~\ref{lem:b}~(2) yield
\begin{align*}
 \trace\widehat a&=\trace a-5\,\diff h,\\*
 \widehat a^{\circ}&=\widehat a-\tfrac15\,b(\trace\widehat a)=a-b(\diff h)-\tfrac15\,b(\trace a-5\,\diff h)=a^{\circ}.
\end{align*}

(2) Since $h$ changes neither $a^{\circ}$ nor the metric by (1), we may assume that $h=0$.
Then $\widehat\omega_\LC=\omega_\LC+\diff f\,\id+K$ by \eqref{eq:cp-LC}.
Since $\diff f\,\id$ anticommutes with matrix-valued 1-forms, we have $\diff_{\widehat\omega_\LC}a^{\circ}=\diff_{\omega_\LC}a^{\circ}+K\wedge a^{\circ}+a^{\circ}\wedge K$.
By the cyclicity of the trace together with $a^{\circ}\wedge e=0$ and $e^{\mathsf T}\wedge a^{\circ}=0$, the difference $\trace(a^{\circ}\wedge\diff_{\widehat\omega_\LC}a^{\circ})-\trace(a^{\circ}\wedge\diff_{\omega_\LC}a^{\circ})$ equals
\[
 2\trace(a^{\circ}\wedge a^{\circ}\wedge K)=2(\grad_gf)^{\mathsf T}(a^{\circ}\wedge a^{\circ}\wedge e)-2(e^{\mathsf T}\wedge a^{\circ}\wedge a^{\circ})\,\grad_gf=0.
\]

(3) Since a conformal-projective change transforms the metric conformally, $\CS(M,g)$ is invariant by Chern and Simons \cite[Theorem 6.3]{Chern_Simons}.
The term $\Delta(g,C^{\circ})$ is invariant by (2).
By (1), $(\trace\widehat a)\wedge\diff(\trace\widehat a)-(\trace a)\wedge\diff(\trace a)=-5\,\diff\bigl(h\,\diff(\trace a)\bigr)$, whose integral over $M$ vanishes by Stokes' theorem.
The remaining assertions follow from Proposition~\ref{prop:trace-split}.
\end{proof}

\section{Conformal-projective flatness of statistical structures}
\label{sec:local}

In this section, we characterize conformal-projective flatness in terms of curvature for statistical structures on $3$-manifolds that are not necessarily closed.

\subsection{Decomposition of the curvature by the Ricci contraction}
\label{subsec:decomposition}

Just as the curvature of a Riemannian metric in dimension $3$ is determined by its Ricci tensor, for a traceless statistical structure the skew-symmetric part $\Omega^{\so}=\Omega_\LC+a\wedge a$ in \eqref{eq:curvature} is determined by a single symmetric matrix, while the symmetric part $\pm\diff_{\omega_\LC}a$ decomposes into a part determined by its Ricci contraction and the part $\Cod$ with vanishing Ricci contraction (Lemma~\ref{lem:curvature}, Definition~\ref{dfn:G}, \eqref{eq:curvature-pm}).
We use this decomposition in \S\ref{subsec:characterization} to characterize conformal-projective flatness and in \S\ref{sec:critical} to compute the first variation.

Throughout this subsection, let $(g,C)$ be a traceless statistical structure on a $3$-manifold $M$, and let $(e_i)$ be a local positively oriented orthonormal frame for $g$.

We set $E\coloneqq e\wedge e^{\mathsf T}$, which is the skew-symmetric matrix-valued 2-form whose $(i,j)$-entry is $e^i\wedge e^j$.
We define the Ricci contraction of an $\End(TM)$-valued 2-form $Z$ to be the bilinear form on $TM$ given by
\[
 \mathrm{Ric}(Z)(Y,W)\coloneqq\trace\bigl(V\mapsto Z(V,W)Y\bigr).
\]
In an orthonormal frame, we regard this as the matrix whose $(j,k)$-entry is $\mathrm{Ric}(Z)(e_j,e_k)$.
When $Z=\Omega_\LC$, this is the Ricci tensor of $g$.
Let $\star$ be the Hodge star operator determined by $g$ and the orientation of $M$, defined by $\star e^1=e^2\wedge e^3$, $\star e^2=e^3\wedge e^1$, and $\star e^3=e^1\wedge e^2$; it acts entrywise on matrix-valued forms.
On 1-forms and 2-forms, we have $\star\star=\id$.
We write $\langle\cdot,\cdot\rangle$ for the inner product on $\End(TM)$-valued 1-forms induced by $g$.

For a symmetric matrix-valued function $S$, the definition $E=e\wedge e^{\mathsf T}$ gives
\begin{align*}
 (ES)(V,W)Y&=g(W,SY)\,V-g(V,SY)\,W,\\
 (SE)(V,W)Y&=g(W,Y)\,SV-g(V,Y)\,SW.
\end{align*}
Taking the trace with respect to $V$ yields
\begin{equation}
 \mathrm{Ric}(ES)=2S,\quad \mathrm{Ric}(SE)=(\trace S)\id-S.
 \label{eq:ric-ES}
\end{equation}

\begin{lem}
\label{lem:curvature}
Let $(g,C)$ be a traceless statistical structure, and at each point let $\mathcal K$ be the space of skew-symmetric matrix-valued 2-forms $Z$ with $Z\wedge e=0$.
\begin{enumerate}
 \item The map $P\mapsto EP+PE$ is an isomorphism from the space of symmetric matrices onto $\mathcal K$, with inverse $Z\mapsto\mathrm{Ric}(Z)-\frac14\bigl(\trace\mathrm{Ric}(Z)\bigr)\id$.
 \item $\Omega^{\so}\in\mathcal K$. Hence there exists a unique symmetric matrix-valued function $P$ such that
  \begin{equation}
   \Omega^{\so}=EP+PE.
   \label{eq:P}
  \end{equation}
  Moreover, $P=\mathrm{Ric}(\Omega^{\so})-\frac14\bigl(\trace\mathrm{Ric}(\Omega^{\so})\bigr)\id$.
 \item If $C=0$, then $P$ is the Schouten tensor of $g$.
\end{enumerate}
\end{lem}

\begin{proof}
(1) This is a statement of linear algebra at each point, and its proof uses only the coframe $e$ at that point.
Let $P$ be a symmetric matrix.
Since $E^{\mathsf T}=-E$, $e^{\mathsf T}\wedge e=0$, and $e^{\mathsf T}\wedge Pe=0$, we have
\[
 (EP+PE)^{\mathsf T}=-(EP+PE),\quad
 (EP+PE)\wedge e=e\wedge(e^{\mathsf T}\wedge Pe)+Pe\wedge(e^{\mathsf T}\wedge e)=0.
\]
Hence $EP+PE\in\mathcal K$.
Applying \eqref{eq:ric-ES} and taking the trace, we obtain
\[
 \mathrm{Ric}(EP+PE)=P+(\trace P)\id,\quad
 P=\mathrm{Ric}(EP+PE)-\frac14\bigl(\trace\mathrm{Ric}(EP+PE)\bigr)\id.
\]
In particular, $P\mapsto EP+PE$ is injective.
The map $Z\mapsto Z\wedge e$ from the $9$-dimensional space of skew-symmetric matrix-valued 2-forms to the $3$-dimensional space of $TM$-valued 3-forms is surjective, since $\star(c\,e^{\mathsf T}-e\,c^{\mathsf T})\wedge e=2c\vol$ for any column vector $c$; hence $\mathcal K$ is $6$-dimensional.
Therefore $P\mapsto EP+PE$ is an isomorphism, and the second formula above gives its inverse.

(2) Applying $\diff_{\omega_\LC}$ to the torsion-free condition $\diff_{\omega_\LC}e=0$ gives the first Bianchi identity $\Omega_\LC\wedge e=0$, and \eqref{eq:torsion} gives $(a\wedge a)\wedge e=0$.
Hence $\Omega^{\so}\in\mathcal K$, and the rest follows from (1).

(3) If $C=0$, then $\Omega^{\so}=\Omega_\LC$, so $\mathrm{Ric}(\Omega^{\so})$ is the Ricci tensor and $P$ is the Schouten tensor of $g$.
\end{proof}

\begin{dfn}
\label{dfn:G}
For a traceless statistical structure $(g,C)$, we set $Q\coloneqq\frac13\mathrm{Ric}(\diff_{\omega_\LC}a)$, and define $\Cod$ and $\Gau$ by
\begin{align}
 \Cod&\coloneqq\diff_{\omega_\LC}a-(EQ-QE)\in\mathcal A^2(M;\End(TM)), \label{eq:Cod}\\
 \Gau&\coloneqq\diff_{\omega_\LC}(Pe)-a\wedge(Qe)\in\mathcal A^2(M;TM). \label{eq:G}
\end{align}
We call $\Cod=0$ the Codazzi equation and $\Gau=0$ the Gauss equation; together, they are called the Gauss--Codazzi equations.
\end{dfn}

\begin{rmk}
\label{rmk:gauss-codazzi}
When $C=0$, we have $Q=0$ and $\Cod=0$, while $P$ is the Schouten tensor of $g$ and $\Gau=\diff_{\omega_\LC}(Pe)$ is the Cotton tensor of $g$.
The terminology in Definition~\ref{dfn:G} follows Marugame: under the identification $g(A(X)Y,Z)=\frac12C(X,Y,Z)$ with Marugame's tensor $A$, the equations $\Cod=0$ and $\Gau=0$ correspond to the $3$-dimensional case of the Codazzi equation \cite[(5.13)]{Marugame_Blaschke} and the Gauss equation \cite[(5.11)]{Marugame_Blaschke} of a conformal Codazzi structure \cite[Definition 5.6]{Marugame_Blaschke}.
\end{rmk}

\begin{lem}
\label{lem:cod}
Let $(g,C)$ be a traceless statistical structure.
\begin{enumerate}
 \item $Q$ is symmetric and traceless.
 \item $\Cod$ is symmetric, $\mathrm{Ric}(\Cod)=0$, and $\trace\Cod=0$.
 \item $\star\Cod$ is symmetric and satisfies $(\star\Cod)\wedge e=0$ and $\trace\star\Cod=0$. Moreover, for any matrix-valued 1-form $\gamma$,
 \begin{equation}
  \trace(\gamma\wedge\Cod)=\langle\gamma,\star\Cod\rangle\vol.
  \label{eq:pairing}
 \end{equation}
\end{enumerate}
\end{lem}

\begin{proof}
(1) We compute $\mathrm{Ric}(\diff_{\omega_\LC}a)$.
We have $(\diff_{\omega_\LC}a)(V,W)=(\nabla^{\LC}_Va)(W)-(\nabla^{\LC}_Wa)(V)$.
Like $a$, $\nabla^{\LC}_Va$ is symmetric and satisfies $(\nabla^{\LC}_Va)(X)Y=(\nabla^{\LC}_Va)(Y)X$, so the cubic form $g((\nabla^{\LC}_Va)(X)Y,Z)$ is totally symmetric in $X,Y,Z$.
Combining this with $\trace\nabla^{\LC}_Wa=\nabla^{\LC}_W\trace a=0$ gives
\begin{align*}
 \mathrm{Ric}(\diff_{\omega_\LC}a)(Y,W)
 &=\trace\bigl(V\mapsto(\nabla^{\LC}_Va)(W)Y\bigr)-\trace\bigl(V\mapsto(\nabla^{\LC}_Wa)(V)Y\bigr)\\*
 &=\sum_ig\bigl((\nabla^{\LC}_{e_i}a)(e_i)W,Y\bigr)-\trace\bigl((\nabla^{\LC}_Wa)(Y)\bigr)\\*
 &=\sum_ig\bigl((\nabla^{\LC}_{e_i}a)(e_i)W,Y\bigr).
\end{align*}
Since each $(\nabla^{\LC}_{e_i}a)(e_i)$ is symmetric, the right-hand side is symmetric in $Y$ and $W$, and by total symmetry and $\trace a=0$ its trace vanishes.
Hence $Q$ is symmetric and traceless.

(2) Since $\diff_{\omega_\LC}a$ is symmetric and $(EQ-QE)^{\mathsf T}=-QE+EQ$ by $E^{\mathsf T}=-E$, $\Cod$ is symmetric.
By \eqref{eq:ric-ES} and (1), we have $\mathrm{Ric}(EQ-QE)=2Q-\bigl((\trace Q)\id-Q\bigr)=3Q$ and $\trace(EQ-QE)=0$, so
\[
 \mathrm{Ric}(\Cod)=\mathrm{Ric}(\diff_{\omega_\LC}a)-3Q=0,\quad \trace\Cod=\trace\diff_{\omega_\LC}a=\diff\trace a=0.
\]

(3) Via $\star$, we rewrite the conditions in (2) as conditions on $\star\Cod$; this is linear algebra at each point.
By a direct computation, for any symmetric matrix-valued 1-form $\beta$, $\star\beta$ is symmetric and
\begin{equation}
 \mathrm{Ric}(\star\beta)\,e=\star(\beta\wedge e),\quad \trace\star\beta=\star\trace\beta.
 \label{eq:ric-star}
\end{equation}
Since $\Cod$ is symmetric by (2), $\star\Cod$ is also symmetric and $\star\star\Cod=\Cod$.
Setting $\beta=\star\Cod$ in \eqref{eq:ric-star}, we see that the conditions $\mathrm{Ric}(\Cod)=0$ and $\trace\Cod=0$ from (2) imply $(\star\Cod)\wedge e=0$ and $\trace\star\Cod=0$, respectively.
Finally, since $\alpha\wedge\star u=\langle\alpha,u\rangle\vol$ for 1-forms $\alpha$ and $u$, \eqref{eq:pairing} follows from $\Cod=\star(\star\Cod)$ and the symmetry of $\star\Cod$.
\end{proof}

Lemma~\ref{lem:cod}~(3) shows that $\star\Cod$ has the same symmetries as the cubic form of a traceless statistical structure; we use this fact in \S\ref{sec:critical} when choosing $\star\Cod$ as a variation direction for the cubic form.

Since $\Omega^{\so}=EP+PE$ and $\diff_{\omega_\LC}a=EQ-QE+\Cod$ by Lemma~\ref{lem:curvature} and \eqref{eq:Cod}, the curvature of a traceless statistical structure decomposes as
\begin{equation}
 \Omega_\pm=E(P\pm Q)+(P\mp Q)E\pm\Cod.
 \label{eq:curvature-pm}
\end{equation}

\subsection{Gauss--Codazzi equations and conformal-projective flatness}
\label{subsec:marugame}
\label{subsec:characterization}

In this subsection, we characterize conformal-projective flatness in terms of $\Cod$, $\Gau$, and $\diff\trace a$ (Proposition~\ref{prop:cp-flat-characterization}).
First, for a traceless statistical structure, we show that $\Cod=0$ and $\Gau=0$ are equivalent to the solvability of a system of equations on the tangent bundle (Lemma~\ref{lem:system}).
Next, we use a known result of Kurose and Matsuzoe stating that the solvability of this system is equivalent to conformal-projective flatness (Fact~\ref{fact:kurose}).

Throughout this subsection, let $U$ be a $3$-manifold, let $(g,C)$ be a statistical structure on $U$, and let $(e_i)$ be a positively oriented local orthonormal frame for $g$.
In this frame, we regard a symmetric $(0,2)$-tensor $T$ and a section $S$ of $\End(TU)$ symmetric with respect to $g$ as symmetric matrix-valued functions; let $\rho$ be a 1-form.
Consider the following system of equations for the triple $(T,S,\rho)$:
\begin{align}
 \Omega_+&=(Se)\wedge e^{\mathsf T}-e\wedge(Te)^{\mathsf T}, \label{eq:sys-gauss}\\
 \diff_{\omega_+}(Se)&=e\wedge\rho, \label{eq:sys-s}\\
 \diff_{\omega_-}(Te)&=e\wedge\rho, \label{eq:sys-t}\\
 \diff\rho&=(Te)^{\mathsf T}\wedge Se. \label{eq:sys-ricci}
\end{align}
Whether this system holds does not depend on the choice of local orthonormal frame.

\begin{lem}
\label{lem:system}
Assume that $(g,C)$ is traceless.
Then $\Cod=0$ and $\Gau=0$ if and only if there exists $(T,S,\rho)$ satisfying \eqref{eq:sys-gauss}--\eqref{eq:sys-ricci}.
\end{lem}

\begin{proof}
We show the following for symmetric matrix-valued functions $T$ and $S$.
\begin{enumerate}
 \item[(i)] \eqref{eq:sys-gauss} holds if and only if $\Cod=0$ and there exists a function $f$ such that
 \[
  T=-(P+Q)+f\,\id,\quad S=P-Q+f\,\id.
 \]
 \item[(ii)] If $T$ and $S$ are of the form in (i), then
 \[
  \diff_{\omega_+}(Se)-\diff_{\omega_-}(Te)=2\,\Gau.
 \]
 \item[(iii)] If \eqref{eq:sys-gauss} holds and $\diff_{\omega_+}(Se)=\diff_{\omega_-}(Te)$, then there exists a 1-form $\rho$ satisfying \eqref{eq:sys-s}--\eqref{eq:sys-ricci}.
\end{enumerate}
The lemma follows from (i)--(iii).
Indeed, suppose that $(T,S,\rho)$ satisfies \eqref{eq:sys-gauss}--\eqref{eq:sys-ricci}.
By (i), we have $\Cod=0$, and $T$ and $S$ are of the form in (i).
Since $\diff_{\omega_+}(Se)=e\wedge\rho=\diff_{\omega_-}(Te)$ by \eqref{eq:sys-s} and \eqref{eq:sys-t}, we obtain $\Gau=0$ by (ii).
Conversely, suppose that $\Cod=0$ and $\Gau=0$, and set $T\coloneqq-(P+Q)$ and $S\coloneqq P-Q$, which are of the form in (i) with $f=0$.
Then \eqref{eq:sys-gauss} holds by (i), and $\diff_{\omega_+}(Se)=\diff_{\omega_-}(Te)$ by (ii).
Hence (iii) gives $\rho$ such that $(T,S,\rho)$ satisfies \eqref{eq:sys-gauss}--\eqref{eq:sys-ricci}.

(i) This is linear algebra at each point.
Since $E=e\wedge e^{\mathsf T}$, we have $ET=e\wedge(Te)^{\mathsf T}$ and $SE=(Se)\wedge e^{\mathsf T}$, so \eqref{eq:curvature-pm} gives
\[
 \Omega_+-(Se)\wedge e^{\mathsf T}+e\wedge(Te)^{\mathsf T}=\Cod+E(T+P+Q)-(S-P+Q)E.
\]
Hence \eqref{eq:sys-gauss} holds if and only if the right-hand side vanishes.
If $\Cod=0$ and $T$ and $S$ are of the form in (i), then $T+P+Q=S-P+Q=f\,\id$, and the right-hand side is $fE-fE=0$.
Conversely, suppose that the right-hand side vanishes.
Subtracting its transpose from the right-hand side and using $E^{\mathsf T}=-E$ and the symmetry of $\Cod$ (Lemma~\ref{lem:cod}~(2)), we obtain
\[
 E(T-S+2P)+(T-S+2P)E=0.
\]
Hence $T+P+Q=S-P+Q$ by Lemma~\ref{lem:curvature}~(1), and therefore
\[
 \Cod+E(T+P+Q)-(T+P+Q)E=0.
\]
Taking the Ricci contraction of both sides and using $\mathrm{Ric}(\Cod)=0$ (Lemma~\ref{lem:cod}~(2)) together with \eqref{eq:ric-ES}, we obtain
\[
 3(T+P+Q)-\trace(T+P+Q)\,\id=0.
\]
Thus $T+P+Q=S-P+Q=f\,\id$ with $f\coloneqq\frac13\trace(T+P+Q)$, so $T$ and $S$ are of the form in (i).
Moreover, $E(T+P+Q)-(T+P+Q)E=fE-fE=0$, so $\Cod=0$.

(ii) From $\omega_\pm=\omega_\LC\pm a$, we have
\[
 \diff_{\omega_+}(Se)-\diff_{\omega_-}(Te)=\diff_{\omega_\LC}\bigl((S-T)e\bigr)+a\wedge\bigl((S+T)e\bigr).
\]
If $T$ and $S$ are of the form in (i), then $S-T=2P$ and $S+T=2f\,\id-2Q$.
Since $a\wedge(fe)=f\,a\wedge e=0$, by \eqref{eq:G} the right-hand side equals
\[
 2\,\diff_{\omega_\LC}(Pe)-2\,a\wedge(Qe)=2\,\Gau.
\]

(iii) We construct $\rho$ from the second Bianchi identity and $\diff_{\omega_+}\diff_{\omega_+}H=\Omega_+\wedge H$.
Since $\omega_\pm$ are torsion-free, we have $\diff_{\omega_\pm}e=0$.
Substituting \eqref{eq:sys-gauss} into the second Bianchi identity $\diff_{\omega_+}\Omega_+=0$ and using $\omega_-=-\omega_+^{\mathsf T}$ together with $\diff_{\omega_-}(Te)=\diff_{\omega_+}(Se)$, we obtain
\begin{align*}
 0&=\diff_{\omega_+}\bigl((Se)\wedge e^{\mathsf T}-e\wedge(Te)^{\mathsf T}\bigr)\\
 &=\diff_{\omega_+}(Se)\wedge e^{\mathsf T}+e\wedge\bigl(\diff_{\omega_-}(Te)\bigr)^{\mathsf T}\\
 &=\diff_{\omega_+}(Se)\wedge e^{\mathsf T}+\bigl(\diff_{\omega_+}(Se)\wedge e^{\mathsf T}\bigr)^{\mathsf T}.
\end{align*}
Hence the matrix $\diff_{\omega_+}(Se)\wedge e^{\mathsf T}$ of $3$-forms is skew-symmetric, and by a direct computation there exists a 1-form $\rho$ such that
\[
 \diff_{\omega_+}(Se)=e\wedge\rho.
\]
Since $\diff_{\omega_-}(Te)=\diff_{\omega_+}(Se)$, this $\rho$ satisfies \eqref{eq:sys-s} and \eqref{eq:sys-t}.
Furthermore, the symmetry of $S$ gives $e^{\mathsf T}\wedge Se=0$; combining this with $\diff_{\omega_+}\diff_{\omega_+}(Se)=\Omega_+\wedge Se$ yields
\[
 -e\wedge\diff\rho=\diff_{\omega_+}(e\wedge\rho)=\diff_{\omega_+}\diff_{\omega_+}(Se)=\Omega_+\wedge Se=-e\wedge(Te)^{\mathsf T}\wedge Se.
\]
Since a $2$-form whose wedge products with $e^1,e^2,e^3$ all vanish must be zero, \eqref{eq:sys-ricci} holds.
\end{proof}

By Lemma~\ref{lem:system}, for a traceless statistical structure, $\Cod=0$ and $\Gau=0$ are equivalent to the solvability of the system \eqref{eq:sys-gauss}--\eqref{eq:sys-ricci}.
On a simply connected manifold, this solvability is known to be equivalent to conformal-projective flatness by a result of Kurose and Matsuzoe.
To state this, we match the system with Kurose's notation.
In Kurose \cite[\S1]{Kurose_cp}, a statistical manifold $(M,\nabla,h)$ corresponds to our statistical structure $(g,\nabla)$ with $h$ denoted by $g$.
Since $\nabla$ is torsion-free, a direct computation shows that, for vector fields $X,Y,Z$, the system \eqref{eq:sys-gauss}--\eqref{eq:sys-ricci} can be written in terms of the curvature $R$ of $\nabla$ as
\begin{align*}
 R(X,Y)Z&=g(Y,Z)SX-g(X,Z)SY-T(Y,Z)X+T(X,Z)Y,\\
 (\nabla_XS)Y-(\nabla_YS)X&=\rho(Y)X-\rho(X)Y,\\
 (\nabla_XT)(Y,Z)-(\nabla_YT)(X,Z)&=\rho(Y)g(X,Z)-\rho(X)g(Y,Z),\\
 (\nabla_X\rho)(Y)-(\nabla_Y\rho)(X)&=T(X,SY)-T(Y,SX).
\end{align*}
If we read Kurose's $(\nabla T)(Y,Z;X)$ as $(\nabla_XT)(Y,Z)$, and similarly for $S$ and $\rho$, then these equations coincide with \cite[(2.9), (2.11), (2.10), (2.12)]{Kurose_cp}, respectively, and the symmetries of $T$ and $S$ coincide with \cite[(2.8), (2.13)]{Kurose_cp}.

\begin{fact}[{\cite[Main theorem]{Matsuzoe_realization}, \cite[Fact 2.8]{Kurose_cp}}]
\label{fact:kurose}
Let $V$ be a connected and simply connected $3$-manifold, and let $(g,\nabla)$ be a statistical structure on $V$.
Then $(g,\nabla)$ is conformally-projectively flat if and only if there exist a symmetric $(0,2)$-tensor $T$, a section $S$ of $\End(TV)$ symmetric with respect to $g$, and a 1-form $\rho$ on $V$ satisfying \eqref{eq:sys-gauss}--\eqref{eq:sys-ricci}.
\end{fact}

\begin{prop}
\label{prop:cp-flat-characterization}
A statistical structure $(g,C)$ is conformally-projectively flat if and only if $\diff\trace a=0$ and $(g,C^{\circ})$ satisfies $\Cod=0$ and $\Gau=0$.
\end{prop}

\begin{proof}
Since conformal-projective flatness is a local condition and $\diff\trace a$, $\Cod$, and $\Gau$ are determined pointwise, it suffices to prove the equivalence on a connected and simply connected neighborhood $V$ of each point.
Proposition~\ref{prop:cp-invariance}~(1) is a pointwise identity and thus also holds for conformal-projective changes by functions on open subsets; in particular, $\diff\trace a$ is invariant under conformal-projective changes.
For a dually flat statistical structure, $\Omega_+=0$; since $\trace\omega_\LC=0$ in an orthonormal frame, we have $\diff\trace a=\diff\trace\omega_+=\trace\Omega_+=0$.
Hence, conformal-projective flatness implies $\diff\trace a=0$.

Next, suppose that $\diff\trace a=0$; then there exists a function $h$ on $V$ such that $\trace a=5\,\diff h$.
Let $(\widehat g,\widehat C)$ be the conformal-projective change by $(0,h)$; by Proposition~\ref{prop:cp-invariance}~(1), we have $\widehat g=g$, $\trace\widehat a=\trace a-5\,\diff h=0$, and $\widehat a^{\circ}=a^{\circ}$, so this change transforms $(g,C)$ into $(g,C^{\circ})$ on $V$.
Since the composition of conformal-projective changes is again a conformal-projective change (\S\ref{subsec:cp}), $(g,C)$ is conformally-projectively flat on $V$ if and only if $(g,C^{\circ})$ is.
Finally, applying Lemma~\ref{lem:system} and Fact~\ref{fact:kurose} to the traceless statistical structure $(g,C^{\circ})$ on $V$, we see that $\Cod=0$ and $\Gau=0$ are equivalent to the existence of $(T,S,\rho)$ satisfying \eqref{eq:sys-gauss}--\eqref{eq:sys-ricci}, and hence to the conformal-projective flatness of $(g,C^{\circ})$ on $V$.
\end{proof}

\section{Critical points of the Chern--Simons functional}
\label{sec:critical}
\label{subsec:first-variation}

In this section, we prove the Main Theorem using $\Cod$ and $\Gau$ introduced in \S\ref{sec:local}, and present its corollaries and an example.
We first compute the first variation of $\CSfunc$ for a family of statistical structures (Theorem~\ref{thm:first-variation}) and show that the criticality condition is $\diff\trace a=0$, $\Cod=0$, and $\Gau=0$ (Proposition~\ref{prop:critical-condition}).
Combining this with Proposition~\ref{prop:cp-flat-characterization} yields the Main Theorem (Theorem~\ref{thm:critical}).

Throughout this section, let $M$ be a closed $3$-manifold; we use the traceless parts $a^{\circ}$ and $C^{\circ}$ from \S\ref{subsec:trace-split}.
A smooth family $(g_t,C_t)$ of statistical structures means a family that is jointly smooth in $(t,x)$, where $t$ is the parameter and $x$ is a point of $M$.
We write $\omega_{\pm,t}$ for its connections, $\omega_{\LC,t}$ for the Levi-Civita connection of $g_t$, and $a_t$ for the corresponding $a$.
We denote the structure at $t=0$ by $(g,C)$, and omit the subscript $t$ for quantities at $t=0$.
We fix a positively oriented orthonormal frame $(e_i)$ for $g$ and its dual coframe $e$.

\begin{dfn}[{cf.~\cite[\S6, p.~66]{Chern_Simons}}]
\label{dfn:functional}
We define the first variation of a smooth family $(g_t,C_t)$ of statistical structures by
\[
 \delta\CS(g_t,C_t)\coloneqq\frac{\diff}{\diff t}\Big|_{t=0}\int_M\CS(\omega_{+,t},\omega_+).
\]
We call $(g,C)$ a critical point of $\CSfunc$ if the first variation vanishes for every family passing through $(g,C)$ at $t=0$.
\end{dfn}

Fix a section $s$ of $\Fr^+(M)$. By \eqref{eq:difference-integral}, we have $\int_M\CS(\omega_{+,t},\omega_+)=\int_Ms^*\CS(\omega_{+,t})-\int_Ms^*\CS(\omega_+)$, and the definition of $\Delta$ gives $\int_Ms^*\CS(\omega_{+,t})=\int_Ms^*\CS(\omega_{\LC,t})+\Delta(g_t,C_t)$.
Hence, in terms of the first variation of the family $(g_t,0)$ with vanishing cubic form, we can write
\begin{equation}
 \delta\CS(g_t,C_t)=\delta\CS(g_t,0)+\frac{\diff}{\diff t}\Big|_{t=0}\Delta(g_t,C_t).
 \label{eq:variation-split}
\end{equation}

Since $a_t=\frac12(\omega_{+,t}-\omega_{-,t})$ is a family of $\End(TM)$-valued 1-forms, its derivative $\dot a$ is independent of the choice of frame, and $\trace\dot a$ equals the derivative of the family $\trace a_t$ of 1-forms.
Applying \eqref{eq:a0} to $g_t$ for each $t$, we write $C^{\circ}_t$ for the traceless part of $C_t$, $a^{\circ}_t$ for the corresponding $a^{\circ}$, and $\dot a^{\circ}$ for its derivative.
Then $(g_t,C^{\circ}_t)$ is also a smooth family of statistical structures.

\begin{lem}
\label{lem:trace-split-variation}
For any smooth family $(g_t,C_t)$ of statistical structures,
\[
 \delta\CS(g_t,C_t)=\delta\CS(g_t,C^{\circ}_t)-\frac1{40\pi^2}\int_M(\trace\dot a)\wedge\diff(\trace a).
\]
\end{lem}

\begin{proof}
The families $(g_t,C_t)$ and $(g_t,C^{\circ}_t)$ have the same metric for each $t$, so applying \eqref{eq:variation-split} and Proposition~\ref{prop:trace-split} gives
\[
 \delta\CS(g_t,C_t)-\delta\CS(g_t,C^{\circ}_t)=-\frac1{80\pi^2}\frac{\diff}{\diff t}\Big|_{t=0}\int_M(\trace a_t)\wedge\diff(\trace a_t).
\]
Since $\int_M(\trace a)\wedge\diff(\trace\dot a)=\int_M(\trace\dot a)\wedge\diff(\trace a)$ by Stokes' theorem, the right-hand side equals $-\frac1{40\pi^2}\int_M(\trace\dot a)\wedge\diff(\trace a)$.
\end{proof}

To derive the first variation formula (Theorem~\ref{thm:first-variation}), we may compute in the frame $(e_i)$ fixed at the beginning of this section, since the first variation is defined as the integral of a relative Chern--Simons form and is independent of the choice of section.
We write $a_t$, $\omega_{\pm,t}$, and $\omega_{\LC,t}$ as matrices in the frame $(e_i)$, and denote by $G_t$ the symmetric matrix $\bigl(g_t(e_i,e_j)\bigr)$ representing $g_t$ in $(e_i)$.
Since $(e_i)$ is orthonormal with respect to $g$, the matrix $G_t$ is the identity at $t=0$, and $\dot G$ is the matrix representing $\dot g$ in $(e_i)$; we also regard this matrix as a section of $\End(TM)$.
For $t\neq0$, the frame $(e_i)$ is not necessarily orthonormal with respect to $g_t$, so $\omega_{\LC,t}$ is not necessarily skew-symmetric and $a_t$ is not necessarily symmetric.

\begin{thm}
\label{thm:first-variation}
Let $(g_t,C_t)$ be a smooth family of statistical structures.
For $\Cod$ and $\Gau$ of $(g,C^{\circ})$, we have
\begin{equation}
 \delta\CS(g_t,C_t)
 =\frac1{8\pi^2}\int_M\Bigl((e^{\mathsf T}\dot G)\wedge\Gau-\trace(\dot a^{\circ}\wedge\Cod)-\frac15(\trace\dot a)\wedge\diff(\trace a)\Bigr).
 \label{eq:first-variation-statistical}
\end{equation}
\end{thm}

\begin{proof}
By Lemma~\ref{lem:trace-split-variation}, it suffices to show that the first variation of the family $(g_t,C^{\circ}_t)$ equals the integral of the first two terms on the right-hand side.
We consider this family below and again denote its connections, together with their values and derivatives at $t=0$, by $\omega_{\pm,t}$, $\omega_\pm$, and $\dot\omega_\pm$. The structure $(g,C^{\circ})$ at $t=0$ is traceless.

First, we express the first variation in terms of curvature.
For each $t$, Lemma~\ref{lem:relative-forms}~(2) gives $\CS(\omega_{+,t},\omega_{-,t})=0$ and $\CS(\omega_+,\omega_-)=0$, so \eqref{eq:cocycle-integral} and \eqref{eq:antisymmetry} yield $\int_M\CS(\omega_{+,t},\omega_+)=\int_M\CS(\omega_{-,t},\omega_-)$.
Applying \eqref{eq:first-variation-cs} to $\omega_{+,t}$ and $\omega_{-,t}$ and taking the average, we obtain from $\dot\omega_\pm=\dot\omega_\LC\pm\dot a^{\circ}$ and \eqref{eq:curvature-pm} that
\begin{equation}
 \begin{aligned}
 \delta\CS(g_t,C^{\circ}_t)&=-\frac1{8\pi^2}\int_M\Bigl(\trace\bigl(\dot\omega_\LC\wedge(EP+PE)\bigr)+\trace\bigl(\dot a^{\circ}\wedge(EQ-QE)\bigr)\\
 &\qquad+\trace(\dot a^{\circ}\wedge\Cod)\Bigr).
 \end{aligned}
 \label{eq:variation-curvature}
\end{equation}

Next, we rewrite the first two terms using $\dot G$.
Since $\diff e+\omega_{\pm,t}\wedge e=0$ for each $t$, differentiating gives $\dot\omega_\LC\wedge e=0$ and $\dot a^{\circ}\wedge e=0$.
Moreover, the compatibility of $\omega_{\LC,t}$ with $g_t$ and the symmetry of $a^{\circ}_t$ with respect to $g_t$ can be written, respectively, as
\[
 \diff G_t=\omega_{\LC,t}^{\mathsf T}G_t+G_t\,\omega_{\LC,t},\quad (a^{\circ}_t)^{\mathsf T}G_t=G_ta^{\circ}_t.
\]
Differentiating at $t=0$ and using the skew-symmetry of $\omega_\LC$ and the symmetry of $a^{\circ}$, we obtain
\[
 \dot\omega_\LC+\dot\omega_\LC^{\mathsf T}=\diff_{\omega_\LC}\dot G,\quad (\dot a^{\circ})^{\mathsf T}-\dot a^{\circ}=\dot Ga^{\circ}-a^{\circ}\dot G.
\]
We multiply both equations on the right by $e$, apply $\dot\omega_\LC\wedge e=0$, $\dot a^{\circ}\wedge e=0$, $a^{\circ}\wedge e=0$, and $\diff_{\omega_\LC}(\dot Ge)=\diff_{\omega_\LC}\dot G\wedge e$, and take the transpose to obtain
\[
 e^{\mathsf T}\wedge\dot\omega_\LC=-\bigl(\diff_{\omega_\LC}(\dot Ge)\bigr)^{\mathsf T},\quad e^{\mathsf T}\wedge\dot a^{\circ}=-(e^{\mathsf T}\dot G)\wedge a^{\circ}.
\]
For any matrix-valued 1-form $X$ and matrix-valued function $Y$, we have
\[
 \trace(X\wedge EY)=(e^{\mathsf T}Y)\wedge(X\wedge e),\quad \trace(X\wedge YE)=e^{\mathsf T}\wedge X\wedge Ye.
\]
Moreover, since $\omega_\LC$ is skew-symmetric,
\[
 \diff\bigl((e^{\mathsf T}\dot G)\wedge Pe\bigr)=\bigl(\diff_{\omega_\LC}(\dot Ge)\bigr)^{\mathsf T}\wedge Pe-(e^{\mathsf T}\dot G)\wedge\diff_{\omega_\LC}(Pe).
\]
From these identities, Stokes' theorem, and \eqref{eq:G}, we obtain
\begin{align*}
 &\int_M\Bigl(\trace\bigl(\dot\omega_\LC\wedge(EP+PE)\bigr)+\trace\bigl(\dot a^{\circ}\wedge(EQ-QE)\bigr)\Bigr)\\*
 &\quad=\int_M\Bigl(-\bigl(\diff_{\omega_\LC}(\dot Ge)\bigr)^{\mathsf T}\wedge Pe+(e^{\mathsf T}\dot G)\wedge a^{\circ}\wedge(Qe)\Bigr)\\
 &\quad=-\int_M(e^{\mathsf T}\dot G)\wedge\bigl(\diff_{\omega_\LC}(Pe)-a^{\circ}\wedge(Qe)\bigr)\\*
 &\quad=-\int_M(e^{\mathsf T}\dot G)\wedge\Gau.
\end{align*}
Substituting this into \eqref{eq:variation-curvature} shows that $\delta\CS(g_t,C^{\circ}_t)$ equals the integral of the first two terms on the right-hand side of \eqref{eq:first-variation-statistical}.
\end{proof}

\begin{prop}
\label{prop:critical-condition}
A statistical structure $(g,C)$ is a critical point of $\CSfunc$ if and only if $\diff\trace a=0$, $\Cod=0$, and $\Gau=0$, where $\Cod$ and $\Gau$ are those of the traceless statistical structure $(g,C^{\circ})$.
\end{prop}

\begin{proof}
Sufficiency follows immediately from Theorem~\ref{thm:first-variation}.

We prove necessity. Suppose that $(g,C)$ is a critical point.
First, fixing the metric at $g$, we set
\[
 u\coloneqq\star\diff\trace a,\quad a_t\coloneqq a+t\Bigl(\star\Cod+\frac15b(u)\Bigr).
\]
Applying Lemma~\ref{lem:cod}~(3) to $(g,C^{\circ})$, we see that $\star\Cod$ is symmetric and traceless and satisfies $(\star\Cod)\wedge e=0$; together with Lemma~\ref{lem:b}~(1), (2), this shows that $a_t$ gives a family of statistical structures with
\[
 \trace a_t=\trace a+tu,\quad a^{\circ}_t=a^{\circ}+t\,{\star\Cod}.
\]
Since $\dot G=0$ and $\diff\trace a=\star u$, Theorem~\ref{thm:first-variation} and \eqref{eq:pairing} show that the first variation of this family is
\[
 -\frac1{8\pi^2}\int_M\Bigl(\langle\star\Cod,\star\Cod\rangle+\frac15\langle u,u\rangle\Bigr)\vol.
\]
Since this vanishes, $\star\Cod=0$ and $u=0$, and hence $\Cod=0$ and $\diff\trace a=0$.

Next, we deduce the symmetry of $\Gau$ from the second Bianchi identity.
For $(g,C^{\circ})$, we use $\Omega^{\so}=\Omega_\LC+a^{\circ}\wedge a^{\circ}$ and $\diff_{\omega_\LC}\Omega_\LC=0$.
Moreover, since $\diff_{\omega_\LC}e=0$ implies $\diff_{\omega_\LC}E=0$, taking the exterior covariant derivative of \eqref{eq:P} leaves only the terms involving $\diff_{\omega_\LC}P$.
From these we obtain the two identities
\begin{align*}
 \diff_{\omega_\LC}\Omega^{\so}&=\diff_{\omega_\LC}a^{\circ}\wedge a^{\circ}-a^{\circ}\wedge\diff_{\omega_\LC}a^{\circ},\\
 \diff_{\omega_\LC}\Omega^{\so}&=E\wedge\diff_{\omega_\LC}P+\diff_{\omega_\LC}P\wedge E=\diff_{\omega_\LC}(Pe)\wedge e^{\mathsf T}-e\wedge\bigl(\diff_{\omega_\LC}(Pe)\bigr)^{\mathsf T}.
\end{align*}
Note that \eqref{eq:torsion} and the symmetry of $a^{\circ}$ imply $a^{\circ}\wedge E=E\wedge a^{\circ}=0$. From this, the two identities above, \eqref{eq:Cod}, and \eqref{eq:G}, a direct computation yields
\[
 e\wedge\Gau^{\mathsf T}-\Gau\wedge e^{\mathsf T}=a^{\circ}\wedge\Cod-\Cod\wedge a^{\circ}.
\]
Since $\Cod=0$, we have $\Gau\wedge e^{\mathsf T}=e\wedge\Gau^{\mathsf T}=(\Gau\wedge e^{\mathsf T})^{\mathsf T}$.
Defining a matrix-valued function $N$ by $\star\Gau=Ne$, we have
\[
 \Gau\wedge e^{\mathsf T}=N\vol.
\]
Hence $N$ is symmetric.

We now let $g_t$ be the metric whose matrix in the frame $(e_i)$ is $\id+tN$. Since $M$ is closed, $g_t$ is positive definite for sufficiently small $\lvert t\rvert$, and $(g_t,C)$ is a family of statistical structures because a totally symmetric cubic form defines a statistical structure with any metric (\S\ref{subsec:statistical}).
With $\Cod=0$, $\diff\trace a=0$, and $\dot G=N$, Theorem~\ref{thm:first-variation} implies that the first variation of this family is
\[
 \frac1{8\pi^2}\int_M(e^{\mathsf T}N)\wedge\Gau=\frac1{8\pi^2}\int_M\trace(N^2)\vol.
\]
By the symmetry of $N$, the vanishing of this integral implies $N=0$, and hence $\Gau=0$.
\end{proof}

\begin{thm}[Main Theorem]
\label{thm:critical}
Let $(g,C)$ be a statistical structure on a closed $3$-manifold $M$. Then $(g,C)$ is a critical point of $\CSfunc$ if and only if $(g,C)$ is conformally-projectively flat.
\end{thm}

\begin{proof}
This follows from Proposition~\ref{prop:critical-condition} and Proposition~\ref{prop:cp-flat-characterization}.
\end{proof}

\begin{cor}
\label{cor:delta-zero}
\begin{enumerate}
 \item If $(g,C)$ is a critical point of $\CSfunc$, then
 \[
  \CS(\omega_+,\omega_\LC)=\CS(\omega_-,\omega_\LC)=0\in\mathcal A^3(M;\R).
 \]
 In particular, $\Delta(g,C)=0$, and the critical value is $\CSval=\CS(M,g)$.
 \item If a smooth family $(g_t,C_t)$ of statistical structures on $M$ is conformally-projectively flat for each $t$, then $\CS(M,g_t)$ is constant in $t$.
\end{enumerate}
\end{cor}

\begin{proof}
(1) By Proposition~\ref{prop:critical-condition} and \eqref{eq:Cod}, we have $\diff\trace a=0$ and $\diff_{\omega_\LC}a^{\circ}=EQ-QE$.
Since $a^{\circ}\wedge E=E\wedge a^{\circ}=0$, the cyclicity of the trace gives $\trace(a^{\circ}\wedge\diff_{\omega_\LC}a^{\circ})=0$, and Lemma~\ref{lem:relative-forms}~(1) applied to $(g,C^{\circ})$ yields $\CS(\omega_\LC+a^{\circ},\omega_\LC)=0$.
Combining this with $\diff\trace a=0$, we obtain the first assertion from \eqref{eq:trace-split} and Lemma~\ref{lem:relative-forms}~(1).
Integrating it gives $\Delta(g,C)=0$, and the formula for the critical value follows from \eqref{eq:fundamental-formula}.

(2) Fix a section $s$ of $\Fr^+(M)$.
Since $(g_t,C_t)$ is a critical point for each $t$ by Theorem~\ref{thm:critical}, \eqref{eq:difference-integral} and Definition~\ref{dfn:functional} imply that the derivative of the real-valued function $t\mapsto\int_Ms^*\CS(\omega_{+,t})$ vanishes for every $t$, so $\CS(M,g_t,C_t)$ is constant.
Since $\CS(M,g_t,C_t)=\CS(M,g_t)$ by (1), the assertion follows.
\end{proof}

\begin{cor}
\label{cor:c-zero}
Let $g$ be a Riemannian metric on $M$.
The following are equivalent.
\begin{enumerate}
 \item $(g,0)$ is a critical point of $\CSfunc$.
 \item $g$ is locally conformally flat.
 \item The form $\Gau$ of $(g,0)$, namely the Cotton tensor $\diff_{\omega_\LC}(Pe)$ of $g$, vanishes.
\end{enumerate}
\end{cor}

\begin{proof}
For any family $(g_t,C_t)$ passing through $(g,0)$ at $t=0$, since $\Delta(g_t,\cdot)$ is a quadratic form on cubic forms as seen in \S\ref{subsec:definition} and $C_t=0$ at $t=0$, the derivative of $\Delta(g_t,C_t)$ at $t=0$ vanishes.
By \eqref{eq:variation-split}, $\delta\CS(g_t,C_t)=\delta\CS(g_t,0)$ is the derivative of $\CS(M,g_t)$.
Hence (1) is equivalent to $g$ being a critical point of $\CS(M,\cdot)$, which is the function $\Phi$ of Chern and Simons \cite[\S6]{Chern_Simons}; by \cite[Corollary 6.14]{Chern_Simons}, this is equivalent to (2).
When $C=0$, we have $\diff\trace a=0$ and $\Cod=0$, so the equivalence of (1) and (3) follows from Proposition~\ref{prop:critical-condition}.
\end{proof}

For a fixed metric, we consider the family $(g,\alpha C)$; its connection $\omega_\LC+\alpha a$ corresponds to the $\alpha$-connection of \cite[\S2.3]{Amari_Nagaoka}, with $\alpha=\pm1$ giving the two dual connections $\omega_\pm$.

\begin{cor}
\label{cor:alpha}
Let $(g,C)$ be a conformally-projectively flat statistical structure on $M$.
\begin{enumerate}
 \item If $g$ is locally conformally flat, then $(g,\alpha C)$ is conformally-projectively flat for all $\alpha\in\R$.
 \item If $g$ is not locally conformally flat, then $(g,\alpha C)$ is conformally-projectively flat if and only if $\alpha=\pm1$.
\end{enumerate}
\end{cor}

\begin{proof}
Let $\alpha\in\R$.
By Theorem~\ref{thm:critical}, being conformally-projectively flat is equivalent to being a critical point of $\CSfunc$, so it suffices to prove the assertions for critical points.
For $\alpha=0$, this reduces to Corollary~\ref{cor:c-zero}. Assume below that $\alpha\neq0$.
Any family passing through $(g,\alpha C)$ at $t=0$ can be written as $(g_t,\alpha C_t)$ for a family $(g_t,C_t)$ passing through $(g,C)$ at $t=0$.
Since $\delta\CS(g_t,C_t)=0$ and $\Delta(g_t,\alpha C_t)=\alpha^2\Delta(g_t,C_t)$ by \eqref{eq:delta-homogeneous}, it follows from \eqref{eq:variation-split} that
\[
 \delta\CS(g_t,\alpha C_t)=(1-\alpha^2)\,\delta\CS(g_t,0).
\]
By \eqref{eq:difference-integral}, $\delta\CS(g_t,0)$ is the derivative of $\CS(M,g_t)$, so by \cite[Corollary 6.14]{Chern_Simons} we have $\delta\CS(g_t,0)=0$ for every family $g_t$ of metrics passing through $g$ at $t=0$ if and only if $g$ is locally conformally flat.
Thus $(g,\alpha C)$ is a critical point if and only if either $\alpha^2=1$ or $g$ is locally conformally flat.
\end{proof}

To see that, for a fixed metric, $\CSval$ captures information about the cubic form invisible to $\CS(M,g)$, we consider Sasakian statistical structures \cite[Definition 2.11]{Furuhata_Sasakian_stat} on lens spaces.
For a positive integer $p$, let $\Gamma$ be the subgroup of $\mathrm{SU}(2)$ generated by $\mathrm{diag}\bigl(\exp(2\pi\sqrt{-1}/p),\exp(-2\pi\sqrt{-1}/p)\bigr)$, and let $e_1,e_2,e_3$ be the left-invariant vector fields on $\mathrm{SU}(2)$ determined by the following elements of its Lie algebra:
\[
 \begin{pmatrix}0&\sqrt{-1}\\ \sqrt{-1}&0\end{pmatrix},\quad
 \begin{pmatrix}0&1\\ -1&0\end{pmatrix},\quad
 \begin{pmatrix}-\sqrt{-1}&0\\ 0&\sqrt{-1}\end{pmatrix}.
\]
They descend to the lens space $L(p,1)\coloneqq\Gamma\backslash\mathrm{SU}(2)$, where $\Gamma$ acts from the left.
We orient $L(p,1)$ so that $(e_i)$ is positively oriented, let $g$ be the metric for which $(e_i)$ is orthonormal, and set $\xi\coloneqq e_3$.
A direct computation shows that, under the identification of $\mathrm{SU}(2)$ with the unit sphere $S^3$ in $\C^2$ via the first column of each element, $g$ is the standard metric and $\xi$ is the Reeb vector field of the standard Sasakian structure \cite[Example 2.15]{Furuhata_Sasakian_stat}.
We set $C(X,Y,Z)\coloneqq-2g(X,\xi)\,g(Y,\xi)\,g(Z,\xi)$; for any $k\in\R$, the statistical structure $(g,kC)$ is the one induced on $L(p,1)$ by the Sasakian statistical structure of \cite[Example 2.14]{Furuhata_Sasakian_stat}.

\begin{prop}
\label{prop:lens}
For any $k\in\R$, the statistical structure $(g,kC)$ on $L(p,1)$ satisfies the following.
\begin{enumerate}
 \item $(g,kC)$ is a critical point of $\CS(L(p,1),\cdot,\cdot)$ if and only if $k=0$.
 \item $\CS(L(p,1),g,kC)\equiv\frac1p\bigl(-1+\frac{k^2}4\bigr)\pmod\Z$.
\end{enumerate}
\end{prop}

\begin{proof}
By a direct computation, $[e_2,e_3]=2e_1$, $[e_3,e_1]=2e_2$, and $[e_1,e_2]=2e_3$.
The form $a$ in \eqref{eq:omega-pm} corresponding to $(g,kC)$ is given by $a(X)Y=k\,g(X,\xi)\,g(Y,\xi)\,\xi$; with respect to $(e_i)$ and its dual coframe $e$, it is represented by the matrix with $(3,3)$-entry $k\,e^3$ and all other entries zero, so $\trace a=k\,e^3$.
Since $\diff\theta(X,Y)=-\theta([X,Y])$ for any left-invariant 1-form $\theta$ and left-invariant vector fields $X,Y$, we have
\[
 \diff e^1=-2e^2\wedge e^3,\quad \diff e^2=-2e^3\wedge e^1,\quad \diff e^3=-2e^1\wedge e^2.
\]
Hence the Levi-Civita connection is the following skew-symmetric matrix satisfying $\diff e+\omega_\LC\wedge e=0$:
\[
 \omega_\LC=\begin{pmatrix}0&-e^3&e^2\\ e^3&0&-e^1\\ -e^2&e^1&0\end{pmatrix}.
\]
Since $\Gamma$ has order $p$, the volume of $L(p,1)$ is $1/p$ of the volume of $S^3$, namely $2\pi^2/p$.

(1) If $k\neq0$, then $\diff\trace a=-2k\,e^1\wedge e^2\neq0$, so $(g,kC)$ is not a critical point by Proposition~\ref{prop:critical-condition}.
When $k=0$, $g$ has constant curvature and is therefore locally conformally flat, so $(g,0)$ is a critical point by Corollary~\ref{cor:c-zero}.

(2) Let $s$ be the section of $\Fr^+(L(p,1))$ determined by the frame $(e_i)$; then $s^*\omega_\LC$ is the matrix above.
A direct computation gives
\[
 s^*\CS(\omega_\LC)=-\frac1{2\pi^2}\vol,\quad \trace(a\wedge\diff_{\omega_\LC}a)=k^2\,e^3\wedge\diff e^3=-2k^2\vol.
\]
Hence the definition of $\Delta$ and \eqref{eq:fundamental-formula} yield
\[
 \CS(L(p,1),g,kC)\equiv\int_{L(p,1)}\Bigl(-\frac1{2\pi^2}+\frac{k^2}{8\pi^2}\Bigr)\vol=\frac1p\Bigl(-1+\frac{k^2}4\Bigr)\pmod\Z.
\]
\end{proof}

\medskip
\noindent\textbf{Acknowledgments.}
The author is grateful to his supervisor, Takefumi Nosaka, for bringing information geometry to his attention and for constant encouragement.
The author also thanks Hajime Fujita for helpful comments.

\medskip
\noindent\textbf{Use of AI tools.}
During the preparation of this paper, the author used large language models for English translation, literature search, and refining proofs.
The author has checked all the proofs and takes full responsibility for the contents of this paper.

\newcommand{\etalchar}[1]{$^{#1}$}
\providecommand{\bysame}{\leavevmode\hbox to3em{\hrulefill}\thinspace}
\providecommand{\MR}{\relax\ifhmode\unskip\space\fi MR }
\providecommand{\MRhref}[2]{
  \href{http://www.ams.org/mathscinet-getitem?mr=#1}{#2}
}
\providecommand{\href}[2]{#2}


\begin{thebibliography}{FHO{\etalchar{+}}17}

\bibitem[AN00]{Amari_Nagaoka}
S.~Amari and H.~Nagaoka, \emph{Methods of information geometry}, Translations of Mathematical Monographs, vol. 191, American Mathematical Society, Providence, RI; Oxford University Press, Oxford, 2000, Translated from the Japanese by Daishi Harada.
\url{https://doi.org/10.1090/mmono/191}

\bibitem[BBG98]{Blazic_Bokan_Gilkey}
N.~Bla{\v{z}}i{\'c}, N.~Bokan, and P.~B. Gilkey, \emph{Pontrjagin forms, {C}hern {S}imons classes, {C}odazzi transformations, and affine hypersurfaces}, J. Geom. Phys. \textbf{27} (1998), no.~3--4, 333--349.
\url{https://doi.org/10.1016/S0393-0440(98)00005-9}

\bibitem[CS74]{Chern_Simons}
S.-S. Chern and J.~Simons, \emph{Characteristic forms and geometric invariants}, Ann. of Math. (2) \textbf{99} (1974), no.~1, 48--69.
\url{https://doi.org/10.2307/1971013}

\bibitem[DJ02]{Dupont_Johansen}
J.~L. Dupont and F.~L. Johansen, \emph{Remarks on determinant line bundles, {C}hern--{S}imons forms and invariants}, Math. Scand. \textbf{91} (2002), no.~1, 5--26.
\url{https://doi.org/10.7146/math.scand.a-14376}

\bibitem[FHO{\etalchar{+}}17]{Furuhata_Sasakian_stat}
H.~Furuhata, I.~Hasegawa, Y.~Okuyama, K.~Sato, and M.~H. Shahid, \emph{Sasakian statistical manifolds}, J. Geom. Phys. \textbf{117} (2017), 179--186.
\url{https://doi.org/10.1016/j.geomphys.2017.03.010}

\bibitem[Kur02]{Kurose_cp}
T.~Kurose, \emph{Conformal-projective geometry of statistical manifolds}, Interdiscip. Inform. Sci. \textbf{8} (2002), no.~1, 89--100.
\url{https://doi.org/10.4036/iis.2002.89}

\bibitem[Lau87]{Lauritzen_stat_manifolds}
S.~L. Lauritzen, \emph{Statistical manifolds}, Differential Geometry in Statistical Inference, IMS Lecture Notes--Monograph Series, vol.~10, Institute of Mathematical Statistics, 1987, pp.~163--216.
\url{https://doi.org/10.1214/lnms/1215467061}

\bibitem[Mar18]{Marugame_Blaschke}
T.~Marugame, \emph{Volume renormalization for the {B}laschke metric on strictly convex domains}, J. Geom. Anal. \textbf{28} (2018), no.~1, 510--545.
\url{https://doi.org/10.1007/s12220-017-9831-2}

\bibitem[Mat98]{Matsuzoe_realization}
H.~Matsuzoe, \emph{On realization of conformally-projectively flat statistical manifolds and the divergences}, Hokkaido Math. J. \textbf{27} (1998), no.~2, 409--421.
\url{https://doi.org/10.14492/hokmj/1351001292}

\bibitem[Mat05]{Matsuzoe_traceless}
\bysame, \emph{Traceless cubic forms on statistical manifolds and {T}chebychev geometry}, PDEs, Submanifolds and Affine Differential Geometry, Banach Center Publications, vol.~69, Polish Academy of Sciences, Institute of Mathematics, Warsaw, 2005, pp.~179--187.
\url{https://doi.org/10.4064/bc69-0-13}

\bibitem[Mor15]{Moroianu_Cotton}
S.~Moroianu, \emph{The {C}otton tensor and {C}hern--{S}imons invariants in dimension 3: an introduction}, Bul. Acad. \c{S}tiin\c{t}e Repub. Mold. Mat. (2015), no.~2(78), 3--20.

\end{thebibliography}
\end{document}